\documentclass{amsart}
\usepackage{amssymb,mathtools,booktabs,array,enumitem,xcolor,tikz}

\definecolor{LinkBlue}{HTML}{1F4E79}
\definecolor{CiteWine}{HTML}{7A1E3A}
\definecolor{UrlTeal}{HTML}{006D77}
\usepackage[
  colorlinks=true,
  linkcolor=LinkBlue,
  citecolor=CiteWine,
  urlcolor=UrlTeal,
  bookmarksnumbered=true,
  bookmarksopen=true,
  unicode=true
]{hyperref}
\hypersetup{
  pdftitle={Counterexamples to the F-conjecture in positive characteristic},
  pdfauthor={Valery Alexeev}
}

\setlist{itemsep=2pt,topsep=4pt}
\numberwithin{equation}{section}

\newtheorem{theorem}{Theorem}[section]
\newtheorem{corollary}[theorem]{Corollary}
\newtheorem{lemma}[theorem]{Lemma}
\newtheorem{proposition}[theorem]{Proposition}
\theoremstyle{definition}
\newtheorem{example}[theorem]{Example}
\newtheorem{remark}[theorem]{Remark}
\newtheorem{question}[theorem]{Question}
\newtheorem*{acknowledgments}{Acknowledgments}
\newtheorem*{aiacknowledgment}{AI acknowledgment}

\newcommand{\cA}{{\mathcal A}}
\newcommand{\cE}{{\mathcal E}}
\newcommand{\cK}{{\mathcal K}}
\newcommand{\cL}{{\mathcal L}}
\newcommand{\cO}{{\mathcal O}}
\newcommand{\cT}{{\mathcal T}}
\newcommand{\cY}{{\mathcal Y}}
\newcommand{\cZ}{{\mathcal Z}}
\newcommand{\bF}{{\mathbb F}}
\newcommand{\bP}{{\mathbb P}}
\newcommand{\bQ}{{\mathbb Q}}
\newcommand{\bR}{{\mathbb R}}
\newcommand{\bZ}{{\mathbb Z}}
\newcommand{\oM}{{\overline M}}
\DeclareMathOperator{\PGL}{PGL}

\DeclareMathOperator{\defect}{def}
\newcommand{\wt}{\widetilde}

\newcommand{\ind}{\mathbf 1}
\newcommand{\abs}[1]{\lvert #1\rvert}

\newcommand{\cc}{^{\mathrm c}}
\newcommand{\symd}{\mathbin{\triangle}}
\newcommand{\qc}{\eta}
\newcommand{\kk}{\kappa}
\newcommand{\Lam}{\Lambda}
\newcommand{\file}[1]{{\tt #1}}

\title[Counterexamples to the F-conjecture]{Counterexamples to the F-conjecture\\ in positive characteristic}
\date{January 4, 2027}
\author{Valery Alexeev}
\email{valery@uga.edu}
\address{Department of Mathematics, University of Georgia, Athens GA 30602, USA}

\begin{document}
\begin{abstract}
  We construct explicit counterexamples to the F-conjecture for
  $\overline{M}_{0,n}$ in every positive characteristic $p$. For $p=2,3,5,7$
  they have $n=33,28,40,17$ marked points, respectively, and for
  every odd prime power $q=p^k\ge 11$ we obtain one over
  $\mathbb{F}_q$ with $n=2(q+1)$. None of these counterexamples lift to
  characteristic 0.
\end{abstract}
\maketitle
\vspace{-1.2\baselineskip}
\setcounter{tocdepth}{1}
\tableofcontents
\vspace{-1.2\baselineskip}

\section{Introduction}\label{sec:intro}

\subsection{The F-conjecture}

Let $\oM_{0,n}$ be the moduli space of stable $n$-pointed rational
curves over an algebraically closed field. It is stratified by
topological type, and the closures of the one-dimensional strata are
called \emph{F-curves}.  The \emph{F-cone} is the cone spanned by
these finitely many classes in the space $N_1(\oM_{0,n},\bR)$ of
curves modulo numerical equivalence, and a divisor is \emph{F-nef} if
it has nonnegative degree on every F-curve. The \emph{F-conjecture}
asserts that the F-cone is the whole cone of effective curves of
$\oM_{0,n}$ or, equivalently, that every F-nef divisor is nef.

We refer the reader to the companion paper
\cite{alexeev2026f-conjecture} for the history and motivation. That
paper proves that the F-conjecture fails in characteristic $0$, which
implies by specialization that it also fails in every positive
characteristic. Indeed, take an F-nef divisor that has negative degree
on some curve in characteristic $0$ and write it as a linear
combination of boundary divisors. Its degrees on
F-curves are independent of the characteristic, and its degree on the
given curve is preserved under specialization. The special cycle may
be reducible, but at least one component has negative degree.

However, the explicit upper bound in \cite{alexeev2026f-conjecture}
for the least $n$ giving a counterexample in characteristic $0$ is
very large. Here we give small, elementary counterexamples over finite
fields in every positive characteristic. To the best of our knowledge,
these are the first explicit counterexamples to the F-conjecture in
any characteristic.  As we have learned, several colleagues,
including June Huh and Jaehoon Kim, independently found the example in
characteristic $7$ with $n=17$ and the family of examples with
$n=2(q+1)$, where $q\ge11$ is an odd prime power.

\subsection{The main results}
Let $p$ be the characteristic and $M_{0,n}\subset\oM_{0,n}$ the open locus
of smooth curves. By Lemma~\ref{lem:more}, a counterexample on $\oM_{0,n}$
gives one on $\oM_{0,n'}$ for every $n'\ge n$.

\begin{theorem}\label{thm:small}
For each of the following four values of $p$ there is a morphism
$f\colon\bP^1\to\oM_{0,n}$ over the indicated field of characteristic $p$, birational onto its
image and meeting $M_{0,n}$, and an integral F-nef divisor $D$ with
$\deg f^*D<0$.
\begin{center}
\normalfont\begin{tabular}{@{}ccrl@{}}
\toprule
$p$ & field & $n$ & proof \\
\midrule
$2$ & $\bF_8$ & $33$ & Theorem~\ref{thm:two}\\
$3$ & $\bF_{27}$ & $28$ & Theorem~\ref{thm:three}\\
$5$ & $\bF_{25}$ & $40$ & Theorem~\ref{thm:five}\\
$7$ & $\bF_7$ & $17$ & Theorem~\ref{thm:seven}\\
\bottomrule
\end{tabular}
\end{center}
\end{theorem}

Our main family of examples is the following.
Let $q\ge7$ be an odd prime power and $d=(q-1)/2$. The $d$-th power of a
nonzero linear form $L$ in $S,T$ over $\bF_q$ is a section $L^d$ of
$\cO_{\bP^1}(d)$. It depends only on the class of $L$ up to
multiplication by nonzero squares, since $c^{2d}=c^{q-1}=1$ for
$c\in\bF_q^\times$. There are $2(q+1)$ such classes. In homogeneous
coordinates $[S:T]$ the sections are
\[
   \pm(T-iS)^d\quad(i\in\bF_q),\qquad\pm S^d .
\]
Two opposite sections give a \emph{pair} of marks.
The sections are pairwise distinct and define the \emph{paired power curve}
$f_q\colon\bP^1\to\oM_{0,2(q+1)}$.

The key property of these sections is that for $u\in\bF_q$ the power
$u^d$ is the quadratic character of $u$: it equals $1$ if $u$ is a
nonzero square, $-1$ if $u$ is not a square, and $0$ if $u=0$. Hence at
a rational point over $\bF_q$ the $2(q+1)$ sections take only the three
values $1,-1,0$ on any rational representative of the point. Exactly
$q$ of them take the value $1$, another $q$ take the value $-1$, and the
remaining two, which form a pair, vanish. Elsewhere their values are
distinct. Thus all collisions of the marks occur over the $q+1$
rational points of the base, and over each of them the marks come
together in two \emph{blocks} of $q$ marks and one pair
(Figure~\ref{fig:fiber}). Consequently $f_q$ meets only the boundary
divisors of the $2(q+1)$ blocks and of the $q+1$ pairs, and the degree
of a divisor on $f_q$ involves only its coefficients at these boundary
divisors and at the classes $\psi_i$ (Proposition~\ref{prop:paireddegree}).

\begin{theorem}[Odd characteristic]\label{thm:odd}
Let $q\ge11$ be an odd prime power and $n=2(q+1)$. The paired power curve
\[
   f_q\colon\bP^1\longrightarrow\oM_{0,n},
\]
defined over $\bF_q$, is a closed immersion meeting the interior $M_{0,n}$, and there is an
integral F-nef divisor $D_q$ on $\oM_{0,n}$ with
\[
   \deg f_q^*D_q=-2(q+1).
\]
\end{theorem}

\begin{samepage}
\begin{corollary}\label{cor:charp}
The least number $n_0(p)$ of marks for which the F-conjecture fails
over $\overline{\bF}_p$ satisfies the following bounds.
\begin{center}
\normalfont\begin{tabular}{@{}lccccc@{}}
\toprule
$p$ & $2$ & $3$ & $5$ & $7$ & $p\ge11$\\
\midrule
Upper bound for $n_0(p)$ & $33$ & $28$ & $40$ & $17$ & $2(p+1)$\\
\bottomrule
\end{tabular}
\end{center}
\end{corollary}
\end{samepage}

\begin{proof}
Apply Theorems~\ref{thm:small} and~\ref{thm:odd}, taking $q=p$ in
the latter. The intersection numbers are unchanged by extension of
the ground field.
\end{proof}

\begin{question}
  Are the bounds on $n_0(p)$ for $p=2,3,5,7$ optimal?
\end{question}

\begin{remark}\label{rem:bounds}
There are three upper bounds for $n_0(p)$, of different kinds.
\begin{enumerate}
\item Corollary~\ref{cor:charp} gives the explicit bound $n_0(p)\le2(p+1)$
for $p\ge11$, which is linear in $p$.
\item For sufficiently large $p$, one can improve this bound
by forgetting most of the marks. This gives an explicit bound that is
logarithmic in $p$. In particular, one has
\[
  n_0(p)\le 2\left\lceil\frac{2}{(0.0105)^2}\log(420p)\right\rceil
  \qquad\text{for }
  p\ge140\,000\,000,
\]
where $\log$ denotes the natural logarithm. The proof is given in the file
\file{asymptotics/proof.pdf} in the repository below.
\item Specializing the characteristic zero counterexample of
\cite{alexeev2026f-conjecture} gives a uniform bound
$n_0(p)\le C$ with an absolute constant $C$. However, the explicit value of $C$
in \cite{alexeev2026f-conjecture} is very large.
\end{enumerate}
\end{remark}

None of the maps constructed in Theorems~\ref{thm:small} and~\ref{thm:odd}
lifts to characteristic zero, even after a finite, possibly inseparable
cover of the source by a smooth complete connected curve. We allow
extensions of the ground field and deformations of the source over a
discrete valuation ring of mixed characteristic. For the proofs see
\file{nonlifting/proof.pdf} in the repository below.

\subsection{The constructions}
In each example we start with sections of a line bundle on $\bP^1$.
At certain rational points of the base many sections take the same value.
We use the resulting blocks of labels to construct the divisors.
Blowing up the collisions gives the boundary intersections of our curve. In
Section~\ref{sec:prelim} we recall this calculation and the criterion
for a divisor to be F-nef.

The divisors in Sections~\ref{sec:two} and~\ref{sec:five} and the auxiliary
divisor $D_r$ in Section~\ref{sec:odd} are defined by distance functions.
We assign a radius $r_X$ to each of several sets of labels $X$, called
\emph{centers}. The value at $I$ is the minimum of $r_X+w(I\symd X)$
over all centers, where $w$ is the weighted size of a set and $\symd$
denotes symmetric difference. Under a submodularity condition
it suffices to check the F-inequalities for four-partitions determined
by two centers (\S\ref{ss:centers}).

In Section~\ref{sec:paired} we study the paired power curves $f_q$ for
odd $q\ge7$. We compute their intersection numbers and prove that they
are closed immersions.

Sections~\ref{sec:two}--\ref{sec:seven} prove Theorem~\ref{thm:small}.
In characteristic two we use the additive polynomial $x^2+x$. In
characteristic three, with $t=T/S$, we take the $27$ powers
$(t-i)^{13}$, $i\in\bF_{27}$, and translate them all by $-t^{13}$. In both cases we also mark the
section at infinity. In characteristic five we forget twelve marks of
$f_{25}$, and in characteristic seven we add the section at infinity
to $f_7$. Each of the four examples has its own F-nef divisor.

In Section~\ref{sec:odd} we construct the divisor of Theorem~\ref{thm:odd}
on $\oM_{0,2(q+1)}$. We start with the divisor $D_r$ whose centers are
the blocks and their complements, all of radius $(q+1)/2$, together with
the empty set and the whole set of labels, of radius zero. It is F-nef
and has degree zero on $f_q$ (Proposition~\ref{prop:Dr}). After multiplication
by a large integer we lower the coefficient of each block by one, correcting
other coefficients so as to preserve the F-inequalities. This gives degree
$-2(q+1)$. The correction matters only for the four-partitions for
which the F-inequality for $D_r$ is an equality. We give four families
covering all such partitions.
For $q>25$ and $q=19,23$ the proof uses no computer calculation.
Its main arithmetic ingredient is that four blocks belonging to distinct
rational points of the base always have a common mark. This follows
from Hasse's bound for the number of points of an elliptic curve.
Appendix~\ref{app:cubic} contains an elementary proof of the estimate
that we need.

\subsection{Computer verification}
The programs and data for the computer verifications in
Sections~\ref{sec:two}--\ref{sec:odd} are in the repository
  \url{https://github.com/valery-uga/F-conjecture-in-char-p}.
The file \file{README.md} describes the calculations and explains how
to reproduce them. Table~\ref{tab:computer} lists the numerical results
and the programs used to check them. Lean verifies every numerical
result in the table, sometimes by a different argument.

\begin{table}[ht]
\caption{Computer verifications}\label{tab:computer}
\small
\begin{tabular}{@{}>{\raggedright\arraybackslash}p{0.18\textwidth}%
  >{\raggedright\arraybackslash}p{0.41\textwidth}%
  >{\raggedright\arraybackslash}p{\dimexpr0.41\textwidth-4\tabcolsep\relax}@{}}
\toprule
Case & Numerical result & Files\\
\midrule
$p=2$, \S\ref{sec:two}
 & the inequalities \eqref{two:sub} and \eqref{two:pair} for pairs of centers
 & \file{p2/check.py}\newline
   \file{p2/centers.txt}\\[5pt]
$p=3$, \S\ref{sec:three}
 & the bound \eqref{three:pair} and the defect bound of Lemma~\ref{three:descent}
 & \file{p3/verify.cpp}\newline
   \file{p3/weights.txt}\\[5pt]
$p=5$, \S\ref{sec:five}
 & the crossing of the splits defined by blocks of different directions,
   the hypotheses of Lemma~\ref{five:test}, and the values of $h$ on the blocks
 & \file{p5/support.py}\newline
   \file{p5/verify.cpp}\newline
   \file{p5/centers40.txt}\\[5pt]
$p=7$, \S\ref{sec:seven}
 & the inequality \eqref{seven:test}
 & \file{p7/check.py}\\[5pt]
$q>25$ and $q=19,23$, \S\ref{sec:uniform}
 & F-nefness in Theorem~\ref{thm:uniform} (proved by hand) & ---\\[5pt]
$q=25,17$, \S\ref{sec:weights}
 & the incidences (C1)--(C5) of Proposition~\ref{prop:incidences}
 & \file{odd/q25.py}\newline
   \file{odd/q17.py}\\[5pt]
$q=13,11$, \S\ref{sec:small}
 & the F-inequalities for the four families in Proposition~\ref{prop:Dr}(2)
 & \file{odd/q11.cpp}\newline
   \file{odd/q13.cpp}\newline
   \file{odd/q11.txt}\newline
   \file{odd/q13.txt}\newline
   \file{odd/tables.py}\\
\bottomrule
\end{tabular}
\end{table}

\begin{acknowledgments}
  I was partially supported by the NSF grant DMS-2501855. I
  benefited from a free GPT subscription via OpenAI's
  Academic Researchers program and a discounted Claude subscription
  via Anthropic's Team plan for Scientists. I am grateful to
  the many colleagues with whom I discussed this
  conjecture over the years, especially Angela Gibney and Dave Swinarski.
\end{acknowledgments}

\begin{aiacknowledgment}
  These examples were found by GPT-6.3 Astra guided by me. GPT-6.3
  Astra and Claude Fable-5.2 were used in writing the paper.  The
  numerical counterexamples in Theorems~\ref{thm:small} and
  \ref{thm:odd} and the bounds in Corollary~\ref{cor:charp} were
  verified in Lean, assuming standard geometric facts about
  \(\overline M_{0,n}\).
\end{aiacknowledgment}

\section{Divisors, F-curves, and curves defined by sections}\label{sec:prelim}

Unless otherwise specified, we work over a field of characteristic $p>0$,
usually a finite field $\bF_q$ with $q$ a power of $p$.

\subsection{Divisor classes}\label{ss:divisors}
Let $V$ be a finite set of \emph{labels} with $\abs V=n\ge4$, and let $\oM_{0,V}\cong\oM_{0,n}$ be
the moduli space of stable rational curves with marked points labeled by $V$.
For $I\subseteq V$ write $I\cc=V\setminus I$. A \emph{split} of $V$ is an unordered pair $\{I,I\cc\}$ with
$I\ne\emptyset,V$. It is \emph{stable} if both sides have at least two labels. A stable split
defines a boundary divisor $\delta_I=\delta_{I\cc}$, the closure of the locus of curves with two
components carrying the marks of $I$ and of $I\cc$. Two splits \emph{cross}, or are
\emph{incompatible}, if each side of one meets both sides of the other.
The corresponding boundary divisors are then disjoint. We write $\psi_i$ for the class
of the cotangent line at the mark $i\in V$.

A function $h\colon 2^V\to\bQ$ is \emph{symmetric} if $h(I)=h(I\cc)$ for all $I$.
This symmetry refers to the two sides of a split. We do not assume invariance
under permutations of the labels. For such a function put
\begin{equation}\label{eq:Dh}
   D_h=\sum_{\{I,I\cc\}\text{ stable}}h(I)\,\delta_I\;-\;\sum_{i\in V}h(\{i\})\,\psi_i ,
\end{equation}
where every stable split occurs once. When $h$ is specified only on splits,
we set $h(\emptyset)=h(V)=0$ since these values do not enter \eqref{eq:Dh}.
With the convention $\delta_{\{i\}}=\delta_{\{i\}\cc}=-\psi_i$ for unstable
splits, $D_h$ is the sum of $h(I)\delta_I$ over all splits.

For disjoint sets of labels we write $AB$ for
$A\cup B$, $ABC$ for $A\cup B\cup C$, and so on. The symmetric difference of two sets is denoted by
$I\symd J$, and $\ind\{\cdots\}$ is $1$ if the condition in braces holds and $0$ otherwise.
For a set function $h$ and $i\notin I$ write
$\Delta_i h(I)=h(I\cup\{i\})-h(I)$.

\subsection{The F-inequalities}\label{ss:finequalities}
An F-curve of $\oM_{0,V}$ determines a partition of $V$ into four nonempty parts $A,B,C,D$, which
we call its \emph{flags}. To represent its numerical class we attach to the four marks of a
varying four-pointed curve (the \emph{spine}) fixed stable tails carrying the marks of the
corresponding flags. A flag with a single label needs no tail. Trivalent tails give the closure
of a one-dimensional stratum. We also call the image of $\oM_{0,4}$ with arbitrary fixed tails
an F-curve.

\begin{lemma}\label{lem:ftest}
Let $h$ be symmetric. The degree of $D_h$ on the F-curve with flags $A,B,C,D$ is
\begin{equation}\label{eq:ftest}
   h(AB)+h(AC)+h(BC)-h(A)-h(B)-h(C)-h(D).
\end{equation}
In particular $D_h$ is F-nef if and only if
\begin{equation}\label{eq:fineq}
   h(AB)+h(AC)+h(BC)\ \ge\ h(A)+h(B)+h(C)+h(D)
\end{equation}
for every partition of $V$ into four nonempty sets.
\end{lemma}

\begin{proof}
This is the standard computation of the intersection numbers of an F-curve $F$ with the boundary
and cotangent classes (see \cite{keel2013contractible,gibney2002towards}). We recall it here. The three
boundary points of $\oM_{0,4}$ are mapped to the divisors of the splits
$\{AB,CD\}$, $\{AC,BD\}$, $\{BC,AD\}$, which $F$ meets transversally, so each of these three
divisors has degree one on $F$. If a flag $X$ has at least two labels, then $F$ lies in $\delta_X$,
and the normal bundle of $\delta_X$ restricted to $F$ is the tensor product of the tangent lines of
the two branches at the node. The branch on the tail is constant and the branch on the spine gives
the tangent line at a mark of $\oM_{0,4}$, of degree $-1$. Hence $\delta_X\cdot F=-1$. If
$X=\{i\}$, then $\psi_i$ restricts to the cotangent class at a mark of $\oM_{0,4}$, of degree one.
An internal node of a fixed tail gives a boundary divisor containing $F$ whose normal bundle has
degree zero on $F$, since both branches are fixed. All remaining boundary divisors are disjoint
from $F$. Also $\psi_i$ has degree zero on $F$ when $i$ lies on a tail. Finally $h(AD)=h(BC)$ by
symmetry. Summing up gives \eqref{eq:ftest}.
\end{proof}

We will refer to the splits $\{AB,CD\}$, $\{AC,BD\}$, $\{BC,AD\}$ as the three \emph{pair splits}
of the partition. Since $h$ is symmetric, either side of each pair split may be used on the left
of \eqref{eq:fineq}.

We call a partition of $V$ into four nonempty sets a \emph{four-partition}, and we call
\[
   \defect_h(A,B,C,D)=h(A)+h(B)+h(C)+h(D)-h(AB)-h(AC)-h(BC),
\]
the right side of \eqref{eq:fineq} minus the left side, its \emph{defect}. By
Lemma~\ref{lem:ftest} the defect is minus the degree of $D_h$ on the F-curve. Thus
$D_h$ is F-nef if and only if no four-partition has positive defect. The defect does
not change when the four flags are permuted. The same expression makes sense when some of
the four sets are empty. If $h(\emptyset)=0$ and one of the four sets is empty, it is zero
by the symmetry of $h$.

\subsection{Curves defined by sections of a line bundle}\label{ss:sections}
We use the following construction. Let $d\ge1$ and let $x_i$, $i\in V$, be pairwise
distinct sections of $\cO_{\bP^1}(d)$ defined over a field $\bF$. Assume that at no geometric point
of $\bP^1$ do all the sections take the same value. We compute intersection numbers and count
collisions, including those at infinitely near points, over an algebraic closure of $\bF$.
This extension does not change degrees. Let
\[
   S_0=\bP\bigl(\cO\oplus\cO(d)\bigr)\longrightarrow\bP^1
\]
be the ruled surface compactifying the total space of $\cO(d)$. It contains the graphs $\sigma_i$ of
the sections $x_i$, with $\sigma_i^2=d$, and the section at infinity $\sigma_\infty$, which is
disjoint from all $\sigma_i$ and has $\sigma_\infty^2=-d$. Over a general point of $\bP^1$ the
$\sigma_i$ meet the fiber in $n$ distinct points, and this defines a rational map from $\bP^1$ to
$\oM_{0,V}$, which extends to a morphism
\[
   f\colon\bP^1\longrightarrow\oM_{0,V}
\]
meeting the interior $M_{0,V}$. In some of our examples we also mark the section at
infinity. Let $*$ be the label of $\sigma_\infty$ and $V^*=V\cup\{*\}$. In the same way
the $n+1$ sections $\sigma_i$ and $\sigma_\infty$ define a morphism
\[
   \wt f\colon\bP^1\longrightarrow\oM_{0,V^*},\qquad f=\pi\circ\wt f,
\]
where $\pi\colon\oM_{0,V^*}\to\oM_{0,V}$ forgets the mark $*$.

To compute with $f$ and $\wt f$ we resolve the collisions of the sections. A
\emph{collision} is a point of $S_0$ through which at least two of the $\sigma_i$ pass. Blow up all
collisions. On the new surface blow up all points through which at least two of the strict
transforms of the $\sigma_i$ pass. Repeat until the strict transforms are pairwise disjoint. For
each point $P$ blown up in this process \emph{record} the set $Y(P)\subseteq V$ of the labels of the
sections through $P$. We obtain a finite list $\cY$ of recorded subsets of $V$, in which a set
occurs as many times as it was recorded. Every recorded set has at least two elements and is
different from $V$.

For example, if exactly two sections $\sigma_i,\sigma_j$ pass through a point of $S_0$, and
$x_i-x_j$ vanishes to order $m$ there, then the set $\{i,j\}$ is recorded $m$ times at this point
and at the points infinitely near to it. If several sections pass through one point of $S_0$ and
meet there pairwise transversally, their set of labels is recorded once.

For $Y\subseteq V$ with
$2\le\abs Y\le n-1$ let $\delta^*_Y$ be the boundary divisor of $\oM_{0,V^*}$ of the split
$\{Y,V^*\setminus Y\}$, and let $\psi_i^*$ be the cotangent classes of $\oM_{0,V^*}$.
Every boundary divisor of $\oM_{0,V^*}$ is of the form $\delta^*_Y$.

\begin{proposition}\label{prop:contacts}
\begin{enumerate}
\item The degrees of the boundary and cotangent classes on $\wt f$ are
\begin{equation}\label{eq:lifted}
\begin{gathered}
   \deg\wt f^*\delta^*_Y=\#\{P:\ Y(P)=Y\},\qquad \deg\wt f^*\psi^*_{*}=d,\\
   \deg\wt f^*\psi^*_i=-d+\#\{P:\ i\in Y(P)\}\quad(i\in V).
\end{gathered}
\end{equation}
\item For every symmetric function $h$ on the subsets of $V^*$,
\begin{equation}\label{eq:contactsstar}
  \deg\wt f^*D_h=d\sum_{i\in V}h(\{i\})-d\,h(\{*\})
       +\sum_{Y\in\cY}\Bigl(h(Y)-\sum_{i\in Y}h(\{i\})\Bigr).
\end{equation}
\item For every symmetric function $h$ on the subsets of $V$,
\begin{equation}\label{eq:contacts}
  \deg f^*D_h=d\sum_{i\in V}h(\{i\})+\sum_{Y\in\cY}\Bigl(h(Y)-\sum_{i\in Y}h(\{i\})\Bigr).
\end{equation}
\end{enumerate}
\end{proposition}

\begin{proof}
Let $S\to S_0$ be the composition of the blow-ups, and denote by $\wt\sigma_i$ the strict
transforms. At each step the total surface is smooth, so a section meets the fiber
in a smooth point. Indeed, at a node with local equation $xy=t$ a section through
the node would give two positive orders of vanishing with sum one. Thus each
blow-up adds a smooth rational component meeting the old fiber in one node.
It follows by induction that the fibers of $S\to\bP^1$ are reduced nodal trees of
smooth rational curves, and that $S\to\bP^1$ with the disjoint sections $\sigma_\infty$ and
$\wt\sigma_i$ is a family of nodal curves with $n+1$ marked points.

The components of the fibers of $S$ are the strict transforms of the fibers of $S_0$ and of the
exceptional curves. The first kind carries the mark $*$ and at least two further special points,
because the sections do not all coincide. The exceptional curve $E_P$ of a point $P$ is joined
by one node to the component on which $P$ lay, and this node separates the marks in $Y(P)$ from all
other marks, including $*$. The sections with labels in $Y(P)$ meet $E_P$ either in marked points of
$E_P$ or in points blown up later. Hence $E_P$ fails to have three special points only if all
these sections pass through the same point $P'$ of $E_P$, in which case $E_P$ has exactly two nodes
and $Y(P')=Y(P)$. Contracting these chains of unmarked curves gives the stable family
$S'\to\bP^1$, which defines the morphism $\wt f$.

(1) The surface $S$ is smooth and its fibers are reduced, so every node of a fiber of $S$ has a local
equation $xy=t$, where $t$ is a local parameter on the base. The nodes of the fibers of $S$
correspond to the blown-up points $P$, and the node of $P$ has type $\{Y(P),V^*\setminus Y(P)\}$. A
chain of $m-1$ contracted curves is bounded by $m$ nodes of the same type, which become one node of
$S'$ with local equation $xy=t^m$. The degree of $\wt f^*\delta^*_Y$ is the sum of the exponents
$m$ over the nodes of type $Y$ of the fibers of $S'$, and this is the number of nodes of type $Y$
of the fibers of $S$. The cotangent degrees are the negatives of the
self-intersections of the sections, which lie in the smooth locus of $S'\to\bP^1$.
No blow-up meets $\sigma_\infty$, and each blow-up on $\sigma_i$ or its
strict transform lowers its self-intersection by one.

(2) Every stable split of $V^*$ has exactly one side $Y$ not containing $*$, and
$2\le\abs Y\le n-1$. Thus \eqref{eq:Dh} for the set of labels $V^*$ reads
\[
   D_h=\sum_{Y\subseteq V,\ 2\le\abs Y\le n-1}h(Y)\,\delta^*_Y-\sum_{i\in V}h(\{i\})\,\psi^*_i
        -h(\{*\})\,\psi^*_* ,
\]
and \eqref{eq:contactsstar} follows from \eqref{eq:lifted}.

(3) It remains to pull $D_h$ back by $\pi$. By the standard formulas
\cite[Lemma~3.1]{arbarello1998calculating-cohomology},
\[
   \pi^*\delta_I=\delta^*_I+\delta^*_{I\cc}\quad(\{I,I\cc\}\text{ stable}),\qquad
   \pi^*\psi_i=\psi_i^*-\delta^*_{V\setminus\{i\}} ,
\]
where $\delta^*_{V\setminus\{i\}}$ is the divisor on which the marks $i$ and $*$ lie on a common
two-pointed tail. Indeed, the extra mark can lie on either side of the split. At the generic
point of each resulting divisor the smoothing parameter of the node pulls back to a local
parameter, so both multiplicities are one. The contraction induces an isomorphism on cotangent
lines at $i$ except where the tail carrying $i$ and $*$ is contracted. Transversally to that
divisor the contraction is a blow-down given near $i$ by $x=su$, where $s$ is a local equation
of the divisor and $u$ a fiber coordinate on the blow-up. Thus the relative differential
$dx=s\,du$ has a simple zero there. Since $h(V\setminus\{i\})=h(\{i\})$, we get
\[
   \pi^*D_h=\sum_{Y\subseteq V,\ 2\le\abs Y\le n-1}h(Y)\,\delta^*_Y-\sum_{i\in V}h(\{i\})\,\psi^*_i ,
\]
and \eqref{eq:contacts} follows from \eqref{eq:lifted}.
\end{proof}

\begin{corollary}\label{cor:negative}
In the situation of Proposition~\ref{prop:contacts} suppose that $h$ is symmetric, that $D_h$ is
F-nef, and that the right-hand side of \eqref{eq:contacts} is negative. Then $f$ is not constant,
and $D_h$ is an F-nef divisor that is not nef. In particular the F-conjecture fails for
$\oM_{0,n}$ over every algebraically closed field containing $\bF$. The same holds for
$\wt f$, $\oM_{0,n+1}$ and a symmetric function on the subsets of $V^*$, with
\eqref{eq:contactsstar} in place of \eqref{eq:contacts}.
\end{corollary}

\begin{proof}
A divisor has degree zero on a constant map. The space $\oM_{0,V}$, its boundary divisors and
the classes $\psi_i$ are defined over the prime field. Each F-class has a representative over
the prime field, obtained by choosing trivalent tails. Intersection numbers do not change under
extension of the ground field.
\end{proof}

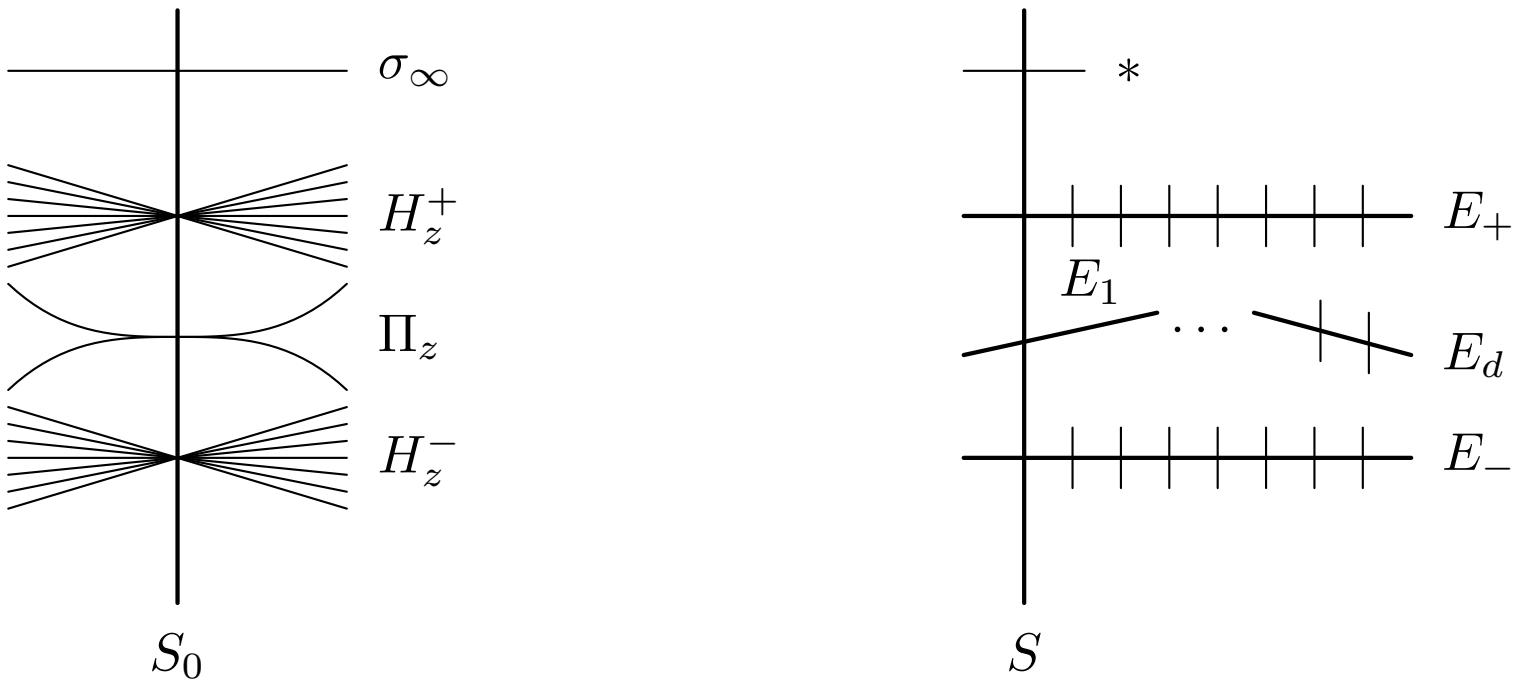
\begin{figure}[ht]
\centering
\begin{tikzpicture}[scale=0.8,line cap=round]
\draw[thick] (0,-0.2) -- (0,4.7);
\draw (-1.4,4.2) -- (1.4,4.2);
\node[right] at (1.5,4.2) {$\sigma_\infty$};
\foreach \s in {-0.3,-0.2,-0.1,0,0.1,0.2,0.3}
  \draw (-1.4,{3-1.4*\s}) -- (1.4,{3+1.4*\s});
\node[right] at (1.5,3) {$H_z^+$};
\draw[domain=-1.4:1.4,samples=40] plot (\x,{2+0.16*\x*\x*\x});
\draw[domain=-1.4:1.4,samples=40] plot (\x,{2-0.16*\x*\x*\x});
\node[right] at (1.5,2) {$\Pi_z$};
\foreach \s in {-0.3,-0.2,-0.1,0,0.1,0.2,0.3}
  \draw (-1.4,{1-1.4*\s}) -- (1.4,{1+1.4*\s});
\node[right] at (1.5,1) {$H_z^-$};
\node[below] at (0,-0.3) {$S_0$};
\begin{scope}[shift={(7,0)}]
\draw[thick] (0,-0.2) -- (0,4.7);
\draw (-0.5,4.2) -- (0.5,4.2);
\node[right] at (0.6,4.2) {$*$};
\draw[thick] (-0.5,3) -- (3.2,3);
\foreach \x in {0.4,0.8,1.2,1.6,2.0,2.4,2.8} \draw (\x,2.75) -- (\x,3.25);
\node[right] at (3.3,3) {$E_+$};
\draw[thick] (-0.5,1.85) -- (1.1,2.2);
\node[above] at (0.55,2.12) {$E_1$};
\node at (1.5,2.05) {$\cdots$};
\draw[thick] (1.9,2.2) -- (3.2,1.85);
\draw (2.45,1.8) -- (2.45,2.3);
\draw (2.85,1.7) -- (2.85,2.2);
\node[right] at (3.3,1.85) {$E_d$};
\draw[thick] (-0.5,1) -- (3.2,1);
\foreach \x in {0.4,0.8,1.2,1.6,2.0,2.4,2.8} \draw (\x,0.75) -- (\x,1.25);
\node[right] at (3.3,1) {$E_-$};
\node[below] at (0,-0.3) {$S$};
\end{scope}
\end{tikzpicture}
\caption{The fibers of $S_0$ (left) and $S$ (right) over a rational point $z$
for the paired power curve, shown for $q=7$. The $q$ sections of each block $H_z^\pm$ pass through
one point with different tangents, and the block is recorded once. The two sections of the zero
pair $\Pi_z$ meet to order $d$, and $\Pi_z$ is recorded $d$ times. The exceptional curves $E_\pm$
carry the marks of the blocks and $E_d$ carries those of $\Pi_z$. The curves
$E_1,\dots,E_{d-1}$ carry no marks and are contracted in the stable family.}
\label{fig:fiber}
\end{figure}

\begin{example}\label{ex:seven}
We illustrate the recorded sets on the paired power curve $f_7$ of the introduction. The
general case is treated in Section~\ref{sec:paired}. Here $d=3$, and there are sixteen
sections of $\cO_{\bP^1}(3)$, namely $\pm(T-iS)^3$ for $i\in\bF_7$ and $\pm S^3$. The nonzero cubes in
$\bF_7$ are $1$ and $-1$. Hence at each of the eight points $z\in\bP^1(\bF_7)$, in the frame
given by a rational representative of $z$, seven sections take the value $1$, seven take the
value $-1$, and two opposite sections vanish. We denote these three sets of labels by
$H_z^+$, $H_z^-$ and $\Pi_z$. By Lemma~\ref{lem:blocks} below, the seven sections of
$H_z^+$ pass through one point of the fiber with different tangents, and similarly for
$H_z^-$. Each of these two sets is therefore recorded once. The two sections of $\Pi_z$
are $\pm L^3$ for a linear form $L$ vanishing at $z$. Their difference vanishes to order three at
$z$, so $\Pi_z$ is recorded three times. At the other points of $\bP^1$ the sixteen sections take
different values. Thus $\cY$ consists of sixteen sets of seven labels, each occurring once,
and eight pairs, each occurring three times (Figure~\ref{fig:fiber}).

Every label belongs to $H_z^+$ or $H_z^-$ for seven of the points $z$ and to $\Pi_z$ for
the eighth. Hence it lies in $7+3=10$ members of $\cY$, counted with multiplicity, and
\eqref{eq:lifted} gives $\deg\wt f^*\psi_i^*=-3+10=7$ for the corresponding map $\wt f$.
Formula \eqref{eq:contacts} reads
\[
   \deg f_7^*D_h=\sum_{z\in\bP^1(\bF_7)}\Bigl(h(H_z^+)+h(H_z^-)+3\,h(\Pi_z)\Bigr)
       -7\sum_{i\in V}h(\{i\}).
\]
\end{example}

\subsection{More marked points}
\begin{lemma}\label{lem:more}
Let $D$ be an F-nef divisor on $\oM_{0,n}$ and let $f\colon C\to\oM_{0,n}$ be a morphism from a
projective curve with $\deg f^*D<0$. Then for every $n'\ge n$ there are an F-nef divisor $D'$ on
$\oM_{0,n'}$ and a morphism $f'\colon C\to\oM_{0,n'}$ with $\deg f'^*D'=\deg f^*D$.
\end{lemma}

\begin{proof}
For $n'=n$ take $D'=D$ and $f'=f$. Suppose $n'>n$ and let
$\pi\colon\oM_{0,n'}\to\oM_{0,n}$ forget the last $n'-n$ marks. Put $D'=\pi^*D$. The image
under $\pi$ of an F-curve with flags $A_1,\ldots,A_4$ is the F-curve whose flags are the intersections of
$A_1,\ldots,A_4$ with the set of the first $n$ marks, if these four intersections are nonempty, and is a
point otherwise. In the first case the F-curve maps isomorphically onto its image. Hence $D'$ is
F-nef. Fix a trivalent stable rational curve with $n'-n+2$ marked points. Attaching it by one of its marks
to the $n$-th mark of an $n$-pointed curve, and using the remaining marks as the marks
$n,n+1,\dots,n'$, defines a morphism $\iota\colon\oM_{0,n}\to\oM_{0,n'}$ with
$\pi\circ\iota=\mathrm{id}$. Take $f'=\iota\circ f$.
\end{proof}

\subsection{Distance functions}\label{ss:centers}
In Sections~\ref{sec:two} and~\ref{sec:five} we take $h$ in \eqref{eq:Dh} to be
a distance function. In Section~\ref{sec:odd} we first construct a distance
function $r$ and then correct a multiple of $r$ to obtain $h$.
Fix positive integers $w_i$, $i\in V$, called \emph{weights}, and put
$w(I)=\sum_{i\in I}w_i$. If no weights are specified, all weights are one and
$w(I)=\abs I$. A \emph{system of centers} is a finite collection of subsets $X\subseteq V$,
called \emph{centers}, each with a \emph{radius} $r_X$, a nonnegative integer, such that
$\emptyset$ is a center of radius zero and the complement of every center is a center
of the same radius. In particular $V$ is a center of radius zero. The centers
$\emptyset$ and $V$ are \emph{trivial}, and the other centers are \emph{proper}. The
\emph{distance function} of the system is
\begin{equation}\label{eq:dist}
   h(I)=\min_X\bigl(r_X+w(I\symd X)\bigr),
\end{equation}
where $X$ runs through all centers. Thus $h(I)$ is the least price of reaching $I$ from a
center, if starting at $X$ costs $r_X$ and changing the label $i$ costs $w_i$. A center $X$ is
\emph{minimizing} for $I$ if it attains the minimum in \eqref{eq:dist}. It is
\emph{exact} if $h(X)=r_X$.

\begin{lemma}\label{lem:distbasic}
Let $h$ be the distance function of a system of centers.
\begin{enumerate}
\item The function $h$ is symmetric, $h(\emptyset)=0$, and $0\le h(I)\le w(I)$ for all $I$.
\item For all $I,J\subseteq V$ one has $\abs{h(I)-h(J)}\le w(I\symd J)$.
\item Let $X$ be a minimizing center for $I$, and let $J\subseteq I\symd X$. Then $X$ is
minimizing for $I\symd J$, and $h(I\symd J)=h(I)-w(J)$. In particular $X$ is exact.
\end{enumerate}
\end{lemma}

\begin{proof}
(1) Complementation permutes the centers and preserves the radii, and
$I\cc\symd X\cc=I\symd X$. The center $\emptyset$ gives $h(I)\le w(I)$, and $h\ge0$ since the
radii are nonnegative.

(2) For every center $X$ we have $w(J\symd X)\le w(I\symd X)+w(I\symd J)$. Hence
$h(J)\le h(I)+w(I\symd J)$, and the same holds with $I$ and $J$ interchanged.

(3) Since $(I\symd J)\symd X=(I\symd X)\setminus J$, we have
$h(I\symd J)\le r_X+w(I\symd X)-w(J)=h(I)-w(J)$. The opposite inequality is (2). For
$J=I\symd X$ this gives $h(X)=r_X$.
\end{proof}

By (3), if $X$ is a minimizing center for $I$, changing a label in which $I$ differs from
$X$ lowers $h$ by exactly the weight of this label.

\begin{lemma}[Submodularity]\label{lem:submod}
Let $h$ be the distance function of a system of centers. Suppose that for every two proper
centers $X,Y$
\begin{equation}\label{eq:sub}
  h(X\cap Y)+h(X\cup Y)\le r_X+r_Y.
\end{equation}
Then $h$ is submodular, that is,
\[
   h(I\cap J)+h(I\cup J)\le h(I)+h(J)\qquad\text{for all }I,J\subseteq V.
\]
In particular $\Delta_ih(I)\ge\Delta_ih(J)$ whenever $I\subseteq J$ and $i\notin J$.
\end{lemma}

\begin{proof}
The inequality \eqref{eq:sub} also holds if one of the centers is trivial. For instance, if
$X=\emptyset$ or $X=V$ it says $h(Y)\le r_Y$, which holds by \eqref{eq:dist}.
Let $X,Y$ be minimizing centers for $I,J$ respectively. Then
\[
\begin{aligned}
  w\bigl((I\cap J)\symd(X\cap Y)\bigr)&+w\bigl((I\cup J)\symd(X\cup Y)\bigr)\\
  &\le w(I\symd X)+w(J\symd Y).
\end{aligned}
\]
This holds label by label. Indeed, record the membership of a label in $I$ and $J$ by two
bits and its membership in $X$ and $Y$ by two bits. Passing to the intersections and unions
sorts each pair of bits, and sorting two pairs of bits cannot
increase the number of mismatches. By Lemma~\ref{lem:distbasic}(2) and \eqref{eq:sub},
\[
\begin{aligned}
   h(I\cap J)+h(I\cup J)&\le h(X\cap Y)+h(X\cup Y)+w(I\symd X)+w(J\symd Y)\\
   &\le r_X+w(I\symd X)+r_Y+w(J\symd Y)=h(I)+h(J).
\end{aligned}
\]
The last assertion is the submodular inequality for the sets $I\cup\{i\}$ and $J$.
\end{proof}

The next lemma is the main tool for verifying the F-inequalities. It says that the
defect does not decrease when one of the three pair splits is moved to a minimizing center.

\begin{lemma}[Descent]\label{lem:descent}
Let $h$ be a submodular distance function. Let $A,B,C,D$ be a four-partition with positive
defect, and let $X$ be a minimizing center for $AB$. Then there is a four-partition
$A',B',C',D'$ with
\[
   A'B'=X,\qquad A'C'=AC,\qquad \defect_h(A',B',C',D')\ge\defect_h(A,B,C,D).
\]
Moreover $X$ is a proper exact center, and $r_X=h(X)\le h(AB)$.
\end{lemma}

\begin{proof}
We change the labels of $AB\symd X$ one at a time in the set $AB$, keeping the set $AC$ fixed.
By Lemma~\ref{lem:distbasic}(3), at each step $X$ remains a minimizing center for the
current set $AB$ and $h(AB)$ decreases by the weight of the label. It suffices to show that
one step does not decrease the defect and leaves the four flags nonempty.

Let $a$ be the label that is changed. Keeping $AC$ fixed, it moves from $A$ to $C$, from
$C$ to $A$, from $B$ to $D$, or from $D$ to $B$. The defect is invariant under
permutations of the flags, and interchanging $A$ with $B$ and $C$ with $D$, or $A$ with
$C$ and $B$ with $D$, preserves the two splits $\{AB,CD\}$ and $\{AC,BD\}$. Replacing $X$ by
$X\cc$ when the two sides of the first split are interchanged, we may therefore assume that
$a$ moves from $A$ to $C$. Write $A'=A\setminus\{a\}$. By the choice of $a$,
\[
   \Delta_ah(A'B)=h(AB)-h(A'B)=w_a .
\]
By submodularity and Lemma~\ref{lem:distbasic}(2),
\[
   w_a=\Delta_ah(A'B)\le\Delta_ah(A')\le w_a .
\]
The set $AC$ is unchanged and $BC$ becomes $BC\cup\{a\}$. Hence the defect changes by
\[
   -\Delta_ah(A')+\Delta_ah(C)+\Delta_ah(A'B)-\Delta_ah(BC)
      =\Delta_ah(C)-\Delta_ah(BC)\ge0,
\]
again by submodularity. In particular the new defect is positive. Therefore $A'$ is
not empty, since the defect is zero when one of the four sets is empty.

At the end $AB$ has become $X$. This set is neither empty nor $V$, so $X$ is proper.
It is exact by Lemma~\ref{lem:distbasic}(3).
\end{proof}

\begin{proposition}\label{prop:centertest}
Let $h$ be the distance function of a system of centers. Suppose that \eqref{eq:sub} holds
for every two proper centers, and that
\begin{equation}\label{eq:pairtest}
\begin{aligned}
 h(X\cap Y)+h(X\setminus Y)&+h(Y\setminus X)+h(X\cup Y)\\
       &\le r_X+r_Y+h(X\symd Y)
\end{aligned}
\end{equation}
for every two proper centers $X,Y$ with $r_X\le r_Y$ and $r_X+2r_Y<w(V)$. Then $D_h$ is F-nef.
\end{proposition}

\begin{proof}
By Lemma~\ref{lem:submod} the function $h$ is submodular. Suppose that some four-partition
has positive defect. Name its flags so that $h(AB)\le h(AC)\le h(BC)$. The sum of the
four flag values is at most $w(V)$ by Lemma~\ref{lem:distbasic}(1), so
$h(AB)+h(AC)+h(BC)<w(V)$ and therefore $h(AB)+2h(AC)<w(V)$.

Apply Lemma~\ref{lem:descent} to $AB$, keeping $AC$ fixed, and then to $AC$, keeping $AB$
fixed. We obtain a four-partition with positive defect, again denoted by $A,B,C,D$, for which
$AB=X$ and $AC=Y$ are proper exact centers. The radii $r_X=h(X)$ and $r_Y=h(Y)$ are at most
the original values of $h(AB)$ and $h(AC)$. Hence the smaller radius plus twice the larger
one is less than $w(V)$. Now
\[
   A=X\cap Y,\qquad B=X\setminus Y,\qquad C=Y\setminus X,\qquad BC=X\symd Y,
\]
and $h(D)=h(X\cup Y)$ by symmetry. Thus \eqref{eq:pairtest}, which is symmetric in $X$ and
$Y$, says that the defect is at most zero, a contradiction.
\end{proof}

\begin{remark}\label{rem:centertest}
Since $h(X\symd Y)$ is the minimum of $r_Z+w(X\symd Y\symd Z)$ over all centers $Z$, the
inequality \eqref{eq:pairtest} is a condition on triples of centers. We use
Proposition~\ref{prop:centertest} in Section~\ref{sec:two} and a variant of it for
triples of centers in Section~\ref{sec:five}. In Section~\ref{sec:three} the function $h$
is given by a table, and we use an approximate version of Lemma~\ref{lem:descent}. In
Section~\ref{sec:odd} there are few centers, and we compare the terms of the minimum
\eqref{eq:dist} directly.
\end{remark}

\section{The paired power curves}\label{sec:paired}

Let $q\ge7$ be an odd prime power. For the paired power curve $f_q$
of the introduction, with $d=(q-1)/2$, put
\[
   \kk=d+1=\frac{q+1}2,\qquad n=2(q+1)=4\kk .
\]

Let $\qc\colon\bF_q\to\{0,1,-1\}$ be the quadratic character. We have $\qc(0)=0$. For $u\ne0$,
$\qc(u)=u^d$ is $1$ or $-1$ depending on whether $u$ is a square. Its values are read as integers
in character sums.

\subsection{The sections}\label{ss:thesections}
Let $\Lam=\bF_qS\oplus\bF_qT$ be the space of linear forms on $\bP^1$ over $\bF_q$. The label set is
\[
   V=(\Lam\setminus\{0\})/(\bF_q^\times)^2 ,
\]
the set of nonzero linear forms modulo multiplication by nonzero squares. It has
$(q^2-1)/d=n$ elements. The section of $\cO_{\bP^1}(d)$ attached to the class of $L$ is
\[
   x_L=L^d ,
\]
which is well defined because $c^{2d}=1$ for $c\in\bF_q^\times$. Fix a nonsquare
$\xi\in\bF_q^\times$. Then $x_{\xi L}=-x_L$. Explicitly, the $n$ sections are
\begin{equation}\label{eq:sections}
   \pm(T-iS)^d\quad(i\in\bF_q),\qquad \pm S^d .
\end{equation}
Thus the two labels in a pair are $L,\xi L$. The pairs correspond to the
points of $\bP(\Lam)$ and also, by taking the zero of $L$, to the points of $\bP^1(\bF_q)$.
For $v\in\bF_q^2$ the value $\qc(L(v))$ depends only on the label of $L$,
since $\qc(c^2u)=\qc(u)$ for $c\in\bF_q^\times$.

We call a point $z\in\bP^1(\bF_q)$ a \emph{direction}. Fix a representative $v_z\in\bF_q^2$ of
$z$, and define
\begin{gather*}
   \Pi_z=\{L\in V:\ L(v_z)=0\},\\
   H_z^{b}=\{L\in V:\ \qc(L(v_z))=b\}\qquad(b=\pm1).
\end{gather*}
We also write $H_z^+$ and $H_z^-$ for $H_z^{1}$ and $H_z^{-1}$.
Thus $\Pi_z$ is a pair, the \emph{zero pair} of $z$, and $V=\Pi_z\sqcup H_z^+\sqcup H_z^-$. The
sets $H_z^\pm$ are the two \emph{blocks} of the direction $z$. Another choice of $v_z$ may
interchange them. There are $q+1$ directions and $n$ blocks.

\begin{lemma}\label{lem:blocks}
\begin{enumerate}
\item Every block has $q$ labels. A block of direction $z$ contains exactly one label of every pair
other than $\Pi_z$.
\item Two blocks of different directions have exactly $d$ common labels.
\item Two different labels $L,L'$ of the same block $H_z^{\pm}$ are linearly independent, and
$x_L-x_{L'}$ has a simple zero at $z$.
\item The two sections of the pair $\Pi_z$ are $\pm L_z^d$, where $L_z$ is a form vanishing at
$z$. Their difference vanishes to order $d$ at $z$ and nowhere else.
\item If $z\in\bP^1(\overline{\bF}_q)$ is not $\bF_q$-rational, the $n$ sections take $n$ different
values at $z$.
\end{enumerate}
\end{lemma}

\begin{proof}
(1) For $c\ne0$ there are $q$ forms with $L(v_z)=c$, and $d$ squares $c$, hence $qd$ forms and
$q$ labels in $H_z^+$. If $L(v_z)\ne0$, exactly one of $L,\xi L$ lies in $H_z^+$.

(2) If $z\ne z'$, then $L\mapsto(L(v_z),L(v_{z'}))$ is an isomorphism $\Lam\to\bF_q^2$. Prescribing the
quadratic characters of the two coordinates leaves $d^2$ forms, that is, $d$ labels.

(3) If $L'=\xi L$, the two labels cannot belong to the same block. Otherwise $L,L'$ are
independent, and
\[
   x_L-x_{L'}=\prod_{c^d=1}(L-cL')
\]
is a product of $d$ pairwise nonproportional forms with coefficients in $\bF_q$, since the $d$-th
roots of unity are the squares of $\bF_q^\times$. Exactly one factor vanishes at $z$, the one with
$c=L(v_z)/L'(v_z)$.

(4) is clear, as $x_{L_z}-x_{\xi L_z}=2L_z^d$.

(5) If $x_L(z)=x_{L'}(z)$ for two different labels, then either $L'=\xi L$ and $L(z)=0$, or some
factor $L-cL'$ in (3) vanishes at $z$. In both cases $z$ is the zero of a nonzero form with
coefficients in $\bF_q$.
\end{proof}

\begin{remark}[The Paley matrix]\label{rem:paley}
The incidences between labels and blocks can be written as follows. Number the pairs by the
points $j\in\bP^1(\bF_q)=\bF_q\cup\{\infty\}$, with $L_j=T-jS$ for $j\in\bF_q$ and
$L_\infty=S$, and write $(j,s)$, $s=\pm1$, for the label with the section $sL_j^d$. Let
$v_z$ be given by $(S,T)=(1,z)$ for $z\in\bF_q$ and by $(S,T)=(0,1)$ for $z=\infty$. Then
\[
   H_z^b=\{(j,s):\ sM_{zj}=b\},\qquad M_{zj}=\qc(L_j(v_z)).
\]
The matrix $M$ has zero diagonal, the entries $M_{zj}=\qc(z-j)$ for $z,j\in\bF_q$, and all
entries one in the row and the column of $\infty$ off the diagonal. Up to the signs of this row and
column it is the Paley conference matrix of order $q+1$.
\end{remark}

\subsection{The curve and its intersection numbers}
The sections \eqref{eq:sections} satisfy the assumptions of \S\ref{ss:sections}
and give the map $f_q\colon\bP^1\to\oM_{0,V}$ of the introduction.

\begin{proposition}\label{prop:paireddegree}
The recorded sets of the paired power curve are, for every direction $z$, the two blocks
$H^+_z,H^-_z$, each recorded once, and the zero pair $\Pi_z$, recorded $d$ times. For every
symmetric function $h$ on the subsets of $V$,
\begin{equation}\label{eq:paireddegree}
   \deg f_q^*D_h=\sum_{z\in\bP^1(\bF_q)}\Bigl(h(H_z^+)+h(H_z^-)+d\,h(\Pi_z)\Bigr)-q\sum_{i\in V}h(\{i\}).
\end{equation}
Equivalently, $\deg f_q^*\delta_{H}=1$ for every block $H$, $\deg f_q^*\delta_{\Pi_z}=d$,
$\deg f_q^*\psi_i=q$, and $f_q^*\delta_I=0$ for all other stable splits.
\end{proposition}

\begin{proof}
By Lemma~\ref{lem:blocks}(5) all collisions lie over the directions. In the frame given by $v_z$,
the sections take the values $1$, $-1$, $0$ at $z$ on $H_z^+$, $H_z^-$, $\Pi_z$. By
Lemma~\ref{lem:blocks}(3) the $q$ sections of a block pass through one point with pairwise
different tangents, so one blow-up separates them and the block is recorded once. By
Lemma~\ref{lem:blocks}(4) the two sections of $\Pi_z$ are separated by $d$ successive blow-ups
(Figure~\ref{fig:fiber}).
Now apply Proposition~\ref{prop:contacts}. A label lies in one block in each of $q$ directions
and in the zero pair of the remaining direction. Thus it occurs $q+d$ times in $\cY$,
so \eqref{eq:contacts} gives \eqref{eq:paireddegree}.
\end{proof}

\begin{proposition}\label{prop:immersion}
The paired power curve $f_q$ is a closed immersion, and it meets the interior $M_{0,V}$.
\end{proposition}

\begin{proof}
We may pass to $\overline{\bF}_q$. Since $f_q$ is proper, it suffices to show that it is
injective on points and on tangent vectors. The directions are mapped to the boundary and the
other points to the interior.

\emph{Boundary points.} The splits $\{H^+_z,(H_z^+)\cc\}$ are different for different directions,
and $f_q$ meets $\delta_{H_z^+}$ only at $z$. Since $\deg f_q^*\delta_{H_z^+}=1$, the curve is
transversal to this smooth divisor at $z$. In particular the differential of $f_q$ does not
vanish at $z$.

\emph{Interior points.} In the affine coordinate $t=T/S$ the sections are $\pm(t-i)^d$ and
$\pm1$. Suppose $f_q(t)=f_q(u)$ for two nonrational points $t,u$. Then some
$\varphi\in\PGL_2$ maps the marked point of every label at $t$ to the marked point of the same
label at $u$. Negation $x\mapsto-x$ exchanges the two marked points of every pair, at $t$ and at
$u$, so $\varphi$ and its conjugate by negation agree on $n$ points, and $\varphi$ commutes with
negation. As $\varphi$ fixes $1$ and $-1$, it is the identity or $x\mapsto1/x$. In the first case
$(t-i)^d=(u-i)^d$ for all $i\in\bF_q$. The difference is a polynomial in $i$ of degree at most
$d-1<q$, so it vanishes identically. Its coefficient of $i^{d-1}$ is $\pm d(t-u)$ and $p\nmid d$,
hence $t=u$. In the second case the polynomial $(t-i)^d(u-i)^d-1$ of degree $q-1$ in $i$ would
have $q$ roots.

\emph{Interior tangent vectors.} The tangent space of $M_{0,V}$ at an $n$-pointed line is the
space of velocities of the marked points modulo the restrictions of the vector fields
$(a+bx+cx^2)\partial_x$. Suppose the velocity of the family at a nonrational $t$ is given by such
a field. The marked points of a pair are $\pm x$ and have opposite velocities, so $a+cx^2=0$
whenever $x$ is a marked point. The marked points $\pm1$ do not move. Thus $a+c=0$ and
$a\pm b+c=0$, so $b=0$. For $x=(t-i)^d$ we have $x^2=(t-i)^{q-1}\ne1$, because $t-i\notin\bF_q$.
Hence $a=c=0$. But the velocity $d(t-i)^{d-1}$ of the marked point $(t-i)^d$ is not zero.
\end{proof}

\section{Characteristic two, \texorpdfstring{$n=33$}{n = 33}}\label{sec:two}

\begin{theorem}\label{thm:two}
Over $\bF_8$ there is a closed immersion $\wt f\colon\bP^1\to\oM_{0,33}$
meeting $M_{0,33}$ and an integral F-nef divisor $D_h$ with $\deg\wt f^*D_h=-2$.
\end{theorem}

\subsection{The curve}
Let $K=\bF_2[u]/(u^3+u+1)$, let $\wp(x)=x^2+x$, and let $K_0=\wp(K)$.
The kernel of $\wp$ is $\bF_2$, so $\abs{K_0}=4$. We take the $32$ sections
of $\cO_{\bP^1}(2)$
\[
   x_{a,c}(t)=\wp(at)+c,\qquad (a,c)\in K\times K_0,
\]
and mark also the section at infinity, with label $*$. Thus the set of
labels is $V=(K\times K_0)\cup\{*\}$, with $33$ elements, and we use
the map $\wt f\colon\bP^1\to\oM_{0,V}$ of \S\ref{ss:sections} that
retains $*$. We call the labels in $K\times K_0$ \emph{finite}. Forgetting all marks except
$(0,0),(1,0),(u,0),*$ gives the cross-ratio
\[
   \frac{\wp(ut)}{\wp(t)}=u\,\frac{ut+1}{t+1}.
\]
This is an automorphism of $\bP^1$, so $\wt f$ is a closed immersion.

For $(a,c),(a',c')\in K\times K_0$ with $a\ne a'$, the collision equation
$\wp((a+a')t)=c+c'$ has two distinct roots in $K$.
Over each $s\in K$ the marks collide in four \emph{blocks} of size eight
\[
   B_{s,k}=\{(a,c):\wp(as)+c=k\},\qquad k\in K_0.
\]
We call $s$ the \emph{direction} of the block. The eight slopes $a$ are
distinct. In the coordinate $v=1/t$ at infinity the sections are
$a^2+av+cv^2$, so the four marks of each \emph{group} $P_a=\{a\}\times K_0$
separate after two blow-ups. Thus the list $\cY$ of \S\ref{ss:sections}
consists of the $32$ blocks, each occurring once, and the eight groups,
each occurring twice. By Proposition~\ref{prop:contacts}(1), $\wt f$ meets
each $\delta_{B_{s,k}}$ with
multiplicity one and each $\delta_{P_a}$ with multiplicity two. These are
all its boundary intersections. Each finite mark has cotangent degree
$-2+8+2=8$ and $*$ has cotangent degree $2$.

\subsection{The divisor}
Our function $h$ is the distance function of a system of centers
$X\subseteq V$ with integral radii $r_X$, in the sense of
\S\ref{ss:centers}, with all weights one:
\begin{equation}\label{two:cost}
   h(I)=\min_X\bigl(r_X+\abs{I\symd X}\bigr).
\end{equation}
By Lemma~\ref{lem:distbasic}, $h$ is symmetric, $h(I)\le\abs I$, and changing one label changes
$h$ by at most one.

The proper centers are given by the following table,
their orbits and complements. We use the group fixing $*$ and acting on the
finite labels by
\[
  (a,c)\longmapsto (\alpha a^\sigma+\beta,\ c^\sigma+\wp(\rho a^\sigma)+k),
\]
where $\alpha\in K^\times$, $\beta,\rho\in K$, $k\in K_0$ and $\sigma\in
\operatorname{Gal}(K/\bF_2)$. To write the subsets, encode $b_0+b_1u+b_2u^2$
by $b_0+2b_1+4b_2$. Then $K_0$ has codes $0,2,4,6$. Using these integers,
give $(a,c)$ the index $j=4a+c/2$ and write $m(X)=\sum_{j\in X}2^j$
for a subset of the finite labels. The table gives $m(X)$ in decimal, as
in the file \file{p2/centers.txt}, and in hexadecimal. In hexadecimal
the digit in position $a$, counted from the right and starting with zero,
shows which of the four labels of the group $P_a$ belong to $X$. The last
column gives the size of the orbit before taking complements.
\[
\begin{array}{@{}rcrrr@{}}
\toprule
m(X)&\text{hexadecimal}&r_X&\abs X&\text{Orbit}\\
\midrule
286331153&\mathtt{11111111}&6&8&32\\
295252821&\mathtt{11993355}&10&14&448\\
861902239&\mathtt{335F959F}&11&20&448\\
858993459&\mathtt{33333333}&12&16&48\\
861377949&\mathtt{3357959D}&12&18&1792\\
287201763&\mathtt{111E59E3}&13&15&1792\\
288716147&\mathtt{11357573}&13&16&5376\\
287267315&\mathtt{111F59F3}&13&17&1792\\
328719797&\mathtt{1397DDB5}&13&19&1792\\
2053875&\mathtt{001F56F3}&14&15&2688\\
286706599&\mathtt{1116CBA7}&14&15&5376\\
3536559&\mathtt{0035F6AF}&14&16&1344\\
4191919&\mathtt{003FF6AF}&14&18&672\\
\bottomrule
\end{array}
\]
The first row represents $B_{0,0}$ and its orbit consists of
all $32$ blocks. Hence $h(B_{s,k})=6$, $h(P_a)=4$ and every singleton
has value one. By \eqref{eq:Dh} and the intersection numbers found above we obtain
\[
   \deg\wt f^*D_h=32\cdot6+16\cdot4-32\cdot8-2=-2.
\]
The four terms are the contributions of the blocks, of the groups,
of the classes $\psi_i$ of the finite marks, and of $\psi_*$.

\subsection{Reduction to pairs of centers}
By Proposition~\ref{prop:centertest} the divisor $D_h$ is F-nef if the
following two finite tests are satisfied. For all pairs of
centers $X,Y$ we check
\begin{equation}\label{two:sub}
  h(X\cap Y)+h(X\cup Y)\le r_X+r_Y.
\end{equation}
For $r_X\le r_Y$ and $r_X+2r_Y<33$ we check in addition
\begin{equation}\label{two:pair}
\begin{aligned}
 h(X\cap Y)+h(X\setminus Y)&+h(Y\setminus X)+h(X\cup Y)\\
       &\le r_X+r_Y+h(X\symd Y).
\end{aligned}
\end{equation}
If either center is $\emptyset$ or $V$, both inequalities follow from
symmetry and $h(X)\le r_X$ for every center $X$. The program
\file{p2/check.py} verifies the remaining cases using the representatives
in \file{p2/centers.txt}.

\begin{proof}[Proof of Theorem~\ref{thm:two}]
The map $\wt f$ is a closed immersion meeting the interior, and
$\deg\wt f^*D_h=-2$, as shown above. The inequalities \eqref{two:sub}
and \eqref{two:pair} are the hypotheses \eqref{eq:sub} and
\eqref{eq:pairtest} of Proposition~\ref{prop:centertest}, with $w(V)=33$.
Hence $D_h$ is F-nef.
\end{proof}

\section{Characteristic three, \texorpdfstring{$n=28$}{n = 28}}\label{sec:three}

Put $K=\bF_3[\theta]/(\theta^3-\theta+1)\cong\bF_{27}$.
From \eqref{eq:sections} for $q=27$ take just the
sections $(T-iS)^{13}$, $i\in K$. On the chart $t=T/S$ translate them
by $-t^{13}$. The leading terms cancel, so we may take the resulting
$27$ sections of $\cO_{\bP^1}(12)$
\begin{equation}\label{three:sections}
   x_i(t)=(t-i)^{13}-t^{13},\qquad i\in K,
\end{equation}
and the section at infinity, with label $*$. Write $V=K\cup\{*\}$.
As in \S\ref{ss:sections}, denote by $\wt f$ the map defined by all $28$ sections.

\begin{theorem}\label{thm:three}
The morphism $\wt f\colon\bP^1\to\oM_{0,28}$ over $\bF_{27}$ is
birational onto its image and meets $M_{0,28}$. There is an integral
F-nef divisor $D$ with $\deg\wt f^*D=-4\,248\,000$.
\end{theorem}

\subsection{The collisions}
The coefficient of $t^{12}$ in $x_i$ is $-i$, so the sections are
distinct at infinity. For $i\ne j$ we have $x_i(t)=x_j(t)$ precisely
when $(t-i)/(t-j)$ is a nontrivial thirteenth root of unity.
These $12$ roots are distinct and belong to $K$. Thus all collisions
are transverse and occur at $z\in K$. Restricting the blocks of
Section~\ref{sec:paired} to the retained labels, with $v_z=(1,z)$, gives
\[
   H_z^b=\{i\in K:(z-i)^{13}=b\},\qquad b=\pm1.
\]
Each has $13$ elements, whose sum is $13z=z$, since the roots of
$T^{13}-b$ sum to zero. This recovers $z$ from the block, so the
$54$ blocks are distinct. Each finite label belongs to $26$ blocks.

After blowing up the two collisions over $z$, the central component
carries the marks $z,*$ and the two nodes. By Proposition~\ref{prop:contacts}(1),
\begin{equation}\label{three:degrees}
   \deg\wt f^*\delta_{H_z^b}=1,\qquad
   \deg\wt f^*\psi_i=14\quad(i\in K),\qquad
   \deg\wt f^*\psi_*=12.
\end{equation}
All other boundary degrees are zero.

\subsection{The divisor}
The group $G$ of order $2106$ acting on $K$ by
\[
   i\longmapsto a i^{3^j}+b,\qquad
   a\in K^\times,\quad b\in K,\quad j=0,1,2,
\]
fixes $*$ and permutes the blocks. We specify a symmetric function
$h$ by giving its values on the $64\,200$ orbits of subsets of $K$,
always taking the side of the split that omits $*$. Number
$a_0+a_1\theta+a_2\theta^2$ by $a_0+3a_1+9a_2$, with $a_i\in\{0,1,2\}$,
and encode a subset by the sum of $2^j$ over its indices $j$.
Each row after the header in \file{p3/weights.txt} gives the least
code in a $G$-orbit and the value of $h$ on that orbit.

Put $\omega(I)=\sum_{i\in I}h(\{i\})$ for $I\subseteq V$, and abbreviate
$\omega(\{i\})$ to $\omega(i)$. The table gives
\[
\begin{aligned}
    \omega(i)&=w=373\,573\,210\quad(i\in K),&
    \omega(*)&=\tau=86\,476\,670,\\
    h(H_z^b)&=2\,633\,951\,730,&
    0&\le h(I)\le\omega(I).
\end{aligned}
\]
Thus $\omega(V)=27w+\tau$.

The function $h$ is not submodular. For instance, for
$I=\{0,2,\theta,2+\theta,\theta^2\}$ the table gives
\[
   \Delta_1 h(I\cup\{1+2\theta\})-\Delta_1 h(I)=3.
\]
Thus by Lemma~\ref{lem:submod} the hypotheses of
Proposition~\ref{prop:centertest} cannot hold. Instead of
checking all four-partitions, we bound the defect
$\defect_h(A,B,C,D)$ of \S\ref{ss:finequalities} by an approximate version of the descent of
Lemma~\ref{lem:descent}, in which every step loses a bounded amount
(Lemma~\ref{three:descent}). The total loss is then absorbed by a constant.
Indeed, allowing an empty part gives defect zero by symmetry and $h(\emptyset)=0$, and
subtracting a constant $c$ from $h$ on every nonempty proper subset
decreases the defect by $c$ when all flags are nonempty. Hence
$D_{h-c}$, with this convention, is F-nef if and only if
$\defect_h(A,B,C,D)\le c$ for every four-partition. Our divisor
will be $D=D_{h-c}$ with $c=32\,000$.

\begin{lemma}\label{three:descent}
For the function $h$ above, $\defect_h(A,B,C,D)\le31\,107$ for every four-partition.
\end{lemma}
\begin{proof}
Put
\[
 \sigma_k=\max_{\substack{\abs I=k,\ i,j\notin I\\ i\ne j}}
       \max\{0,\Delta_i h(I\cup\{j\})-\Delta_i h(I)\},\qquad
 \sigma=\sum_{k=0}^{26}\sigma_k.
\]
Adding the elements of $J\setminus I$ one at a time gives
\begin{equation}\label{three:tel}
   \Delta_i h(J)-\Delta_i h(I)\le\sum_{\abs I\le k<\abs J}\sigma_k
   \qquad(I\subseteq J,\ i\notin J).
\end{equation}
For $\gamma=550$ call $X$ a \emph{$\gamma$-center} if
\[
   h(X\symd\{i\})+\omega(i)-h(X)>\gamma\qquad(i\in V).
\]
Thus a set that is not a $\gamma$-center can be changed in one label $i$ so that $h$
drops by at least $\omega(i)-\gamma$. The $\gamma$-centers play the role of the
exact centers of \S\ref{ss:centers}.
The program \file{p3/verify.cpp} gives $\sigma=265$
and verifies the following bound for nonempty proper $\gamma$-centers.
For two $\gamma$-centers $X,Y$ with $h(X)\le h(Y)$ and $h(X)+2h(Y)<\omega(V)$,
\begin{equation}\label{three:pair}
\begin{aligned}
   &h(X\cap Y)+h(X\setminus Y)+h(Y\setminus X)+h(X\cup Y)\\
   &\qquad{}-h(X)-h(Y)-h(X\symd Y)\le137.
\end{aligned}
\end{equation}
If either $\gamma$-center is $\emptyset$ or $V$, the left-hand side of
\eqref{three:pair} is zero by symmetry and $h(\emptyset)=0$.

Suppose the defect is positive. Order the flags so that $h(X)\le h(Y)\le h(Z)$,
where $X=AB$, $Y=AC$ and $Z=BC$. Then $h(X)+h(Y)+h(Z)<\omega(V)$, since
the sum of the four flag values is at most $\omega(V)$. The left side of
\eqref{three:pair} is the defect and is unchanged
by complementing either set.

As long as $X$ is not a $\gamma$-center, replace $X$ by $X\symd\{i\}$,
choosing $i$ so that $h(X)$ drops by at least $\omega(i)-\gamma$.
Keep $Y$ fixed. After complementing one or both sets if necessary,
we may assume $i\in A$, so $i$ moves from $A$ to $C$. Write
$A'=A\setminus\{i\}$ and $m(S)=\Delta_i h(S)$. By symmetry of $h$
the change in the defect is
\[
\begin{aligned}
   &m(A'B)-m(A')+m(C)-m(BC)\\
   &\qquad{}=m(A'B)-m(A')+m(A'D)-m(A'BD).
\end{aligned}
\]
Apply \eqref{three:tel} to the first and last inclusions in the chain
$\emptyset\subseteq A'\subseteq A'D\subseteq A'BD$. The two ranges of
summation are disjoint, so
\[
   m(A')-m(\emptyset)+m(A'BD)-m(A'D)\le\sigma.
\]
Since $m(\emptyset)=\omega(i)$ and $m(A'B)\ge\omega(i)-\gamma$ by the
choice of $i$, the defect decreases by at most $\gamma+\sigma$.

Once $X$ is a $\gamma$-center, do the same for $Y$, keeping $X$ fixed. The two final values,
in increasing order, still satisfy the bound required in
\eqref{three:pair}, since each value only decreases.

Initially $h(X)+h(Y)<2\omega(V)/3$, so the number of moves of finite labels
is at most $\lfloor 2\omega(V)/(3(w-\gamma))\rfloor=18$. In each of the two
stages there cannot be two consecutive moves of $*$, as the second
would undo the first. Thus there are at most $38$ moves in all, and
\[
  \defect_h(A,B,C,D)\le137+38(\gamma+\sigma)=31\,107.\qedhere
\]
\end{proof}

\begin{proof}[Proof of Theorem~\ref{thm:three}]
The sections are pairwise distinct away from the $27$ points of $K$,
so $\wt f$ meets the interior. By \eqref{three:degrees} it is
birational onto its image. Lemma~\ref{three:descent} gives F-nefness
of $D$ since $31\,107<c$. By \eqref{three:degrees} we obtain
\[
   \deg\wt f^*D=54\cdot2\,633\,951\,730-378w-12\tau+336c
                   =-4\,248\,000.
\]
Here the $54$ blocks contribute $54\,(h(H_z^b)-c)$, the classes $\psi_i$ of the $27$
finite marks contribute $-14\cdot27\,(w-c)$, and $\psi_*$ contributes $-12\,(\tau-c)$,
so that $c$ occurs with the coefficient $-54+378+12=336$.
\end{proof}

\section{Characteristic five, \texorpdfstring{$n=40$}{n = 40}}\label{sec:five}

\begin{theorem}\label{thm:five}
Over $\bF_{25}$ there is a morphism $f\colon\bP^1\to\oM_{0,40}$,
birational onto its image and meeting $M_{0,40}$, and an integral
F-nef divisor $D_h$ with $\deg f^*D_h=-96$.
\end{theorem}

\subsection{The curve}
We obtain $f$ by forgetting twelve marks of the paired power
curve $f_{25}$ of Section~\ref{sec:paired}. Let $K=\bF_5[u]/(u^2-2)$ and
$\Omega=\bP^1(K)$. Number $a+bu$ by
$a+5b$, where $0\le a,b\le4$, and $\infty$ by $25$. For $j\in\Omega$
and $s=\pm1$ consider the sections of $\cO_{\bP^1}(12)$ given by
\[
 x_{j,s}=s\ell_j^{12},\qquad
 \ell_j=T-jS\quad(j\ne\infty),\qquad \ell_\infty=S .
\]
Number the labels $(j,+),(j,-)$ by $2j,2j+1$ respectively, using
the above numbering. Of the $52$ labels delete
\[
 0,\ 2,\ 4,\ 6,\ 8,\ 10,\ 12,\ 27,\ 36,\ 41,\ 43,\ 50 .
\]
Write $V$ for the remaining labels and $P_j$ for the subset with
first coordinate $j$. Thus we keep $14$ complete pairs and $12$ single marks.

Over $z\in\Omega$ use the representative $(1,z)$ for finite $z$ and
$(0,1)$ for $\infty$. The sections with labels in $P_z$ vanish at $z$.
As in Remark~\ref{rem:paley}, the two restricted blocks are
\[
 H_z^b=\{(j,s)\in V:sM_{zj}=b\},\quad b=\pm1,
\]
where
\[
 M_{zj}=
 \begin{cases}
  0&z=j,\\
  1&\text{exactly one of }z,j\text{ is }\infty,\\
  \qc(z-j)&\text{otherwise}.
 \end{cases}
\]
By Lemma~\ref{lem:blocks} each block of $f_{25}$ contains one label
from every pair except its zero pair. Thus at least $13$ of the $14$
complete pairs contribute a label to each block. The collisions
within a block are transverse, and the partners
of each complete pair meet to order twelve. It follows that the list
$\cY$ of \S\ref{ss:sections} consists of the $52$ blocks $H_z^b$
once each and the $14$ complete pairs twelve times each. The two blocks in one direction
$z$ give different splits since $P_z\ne\emptyset$. Blocks in different
directions give crossing splits, as verified by \file{p5/support.py}.

In particular $\deg f^*\delta_{H_z^b}=1$, so $f$ is birational onto
its image. Each section belongs to $25$ blocks. Hence the cotangent
degrees are $25$ for a mark in a complete pair and $13$ for a single
mark, by subtracting $12$ from the respective numbers of blow-ups.

\subsection{The divisor}
Give a label in a complete pair weight $c=1081$, and a single mark
weight $2c$. Write $w(I)$ for the sum of the weights in $I$. Thus
$w(P_j)=2c$ for every $j$, and $w(V)=52c$. Our function $h$ is the
distance function of a system of centers $X\subseteq V$ with nonnegative
integral radii $r_X$, in the sense of \S\ref{ss:centers}, with these weights:
\begin{equation}\label{five:h}
 h(I)=\min_X\{r_X+w(I\symd X)\}.
\end{equation}
By Lemma~\ref{lem:distbasic}, $h$ is symmetric,
$h(I)\le w(I)$,
\[
 \abs{h(I)-h(I')}\le w(I\symd I'),
\]
and every center attaining the minimum at some $I$ is exact.

We use a group $G$ of permutations of $V$. Apply either the identity
or the fifth power to the coefficients of the forms $\ell_j$, followed
by an invertible linear change of $S,T$ over $K$. If $\ell_j$ goes to
$\lambda\ell_k$, send $(j,s)$ to $(k,\epsilon s\qc(\lambda))$ with
one common sign $\epsilon=\pm1$. Take all such permutations preserving
$V$. They preserve the weights and permute the blocks.

The file \file{p5/centers40.txt} specifies
$480\,070$ families of centers in addition to $\emptyset,V$.
A family consists of one $G$-orbit and its complements with a common
radius. For this file renumber the surviving labels from $0$ to $39$
in increasing order of their original numbers. Each row after the header
gives the code $\sum_{j\in X}2^j$ of a representative $X$, the radius
and the orbit size before taking complements.
Order the families by increasing radius, breaking ties by file
order. We give the test used to check the F-inequalities for this list.

\begin{lemma}\label{five:test}
Suppose that for every two centers $X,Y$ one has
\begin{equation}\label{five:two}
 h(X\cap Y)+h(X\cup Y)\le r_X+r_Y .
\end{equation}
Suppose also that for nonempty proper centers $X,Y,Z$ in families with indices
$i\le j\le k$ one has
\begin{equation}\label{five:three}
 \begin{aligned}
 &h(X\cap Y)+h(X\setminus Y)+h(Y\setminus X)+h(X\cup Y)\\
 &\hspace{3em}\le r_X+r_Y+r_Z+w(X\symd Y\symd Z).
 \end{aligned}
\end{equation}
Then $D_h$ is F-nef.
\end{lemma}

\begin{proof}
By \eqref{five:two} and Lemma~\ref{lem:submod}, $h$ is submodular.
Suppose \eqref{eq:fineq} fails for some four-partition. Apply
Lemma~\ref{lem:descent} to $AB$, keeping $AC$ fixed, and then to $AC$,
keeping $AB$ fixed. This gives a four-partition $A,B,C,D$ for which
\eqref{eq:fineq} fails and $AB=X$, $AC=Y$ are proper exact centers.

Among all violations with $AB=X$, $AC=Y$ exact centers choose one
minimizing the sum $i+j$ of their family indices, with $i\le j$.
Choose a minimizing center $Z$ at $BC=X\symd Y$. By
Lemma~\ref{lem:descent}, moving $BC$ to
$Z$ with $AB$ fixed would again preserve the violation. Thus $Z$
is neither $\emptyset$ nor $V$ and its index is at least $j$ by
minimality. Since $X,Y$ are exact and $Z$ is minimizing for $X\symd Y$,
the right side of \eqref{five:three} is $h(AB)+h(AC)+h(BC)$. Thus
\eqref{five:three} is precisely \eqref{eq:fineq}
for this partition, a contradiction.
\end{proof}

\begin{proof}[Proof of Theorem~\ref{thm:five}]
The program \file{p5/verify.cpp} verifies the two inequalities
of Lemma~\ref{five:test}. It also gives $h(\{a\})=w(\{a\})$,
$h(P_j)=2c$ and the following values on blocks.
\[
\begin{array}{crr}
\toprule
 w(H_z^b)/c & h(H_z^b)&\text{Number of blocks}\\
\midrule
 20&14\,053&12\\
 25&14\,029&4\\
 25&14\,053&24\\
 30&14\,053&12\\
\bottomrule
\end{array}
\]
Since the complete pairs contribute zero to the second sum in
\eqref{eq:contacts}, we obtain
\[
\begin{aligned}
 \deg f^*D_h&=\sum_{z,b} h(H_z^b)-(25-12)\cdot52c\\
 &=48\cdot14\,053+4\cdot14\,029-676c=-96 .
\end{aligned}
\]
\end{proof}

\section{Characteristic seven, \texorpdfstring{$n=17$}{n = 17}}\label{sec:seven}

Let $V$ be the set of sixteen labels of \eqref{eq:sections} for $q=7$.
As in \S\ref{ss:sections}, we add to $f_7$ the section at infinity
of the ruled surface with label $*$. This gives the map
\[
   \wt f_7\colon\bP^1\longrightarrow\oM_{0,V\cup\{*\}}\cong\oM_{0,17}.
\]

\subsection{The blocks}
Each block has seven labels. By Lemma~\ref{lem:blocks}(2)
two blocks of different directions have three common labels. The two
blocks of the same direction are disjoint. Thus the sixteen blocks
are distinct. By Proposition~\ref{prop:paireddegree} each block occurs
once and each pair three times in the list of recorded sets, as in
Example~\ref{ex:seven}. Marking
the section at infinity leaves this list unchanged, since it is
disjoint from all sixteen sections.

\subsection{The divisor}
For $I\subseteq V$ put $m=\abs I$ and
\[
   a=\max_H\abs{I\cap H},\qquad b=\max_H\abs{I\setminus H},\qquad
   c=\max_{\abs{H\cap H'}=3}\abs{I\cap(H\cup H')},
\]
where $H,H'$ run through the blocks. Put
\begin{align*}
   g(I)=\max\{&0,\ 5m-43,\ 3m+2c-41,\ 5a-28,\ 3a+2b-30,\\
              &m+3a+c-32,\ a+c-12,\ b-6\}.
\end{align*}
Thus $g(V)=37$, $g(H)=7$ for a block $H$, and $g(I)=0$ if $\abs I\le2$.
Let $h$ be the symmetric function on the subsets of $V\cup\{*\}$ with
$h(I)=-g(I)$ for $I\subseteq V$. Then $h(\{*\})=-g(V)=-37$ and $h$
vanishes on the other singletons, so the divisor \eqref{eq:Dh} is
\[
   D_h=37\,\psi_*-\sum_{I\subseteq V,\ 2\le\abs I\le15}g(I)\,\delta_I .
\]
\begin{samepage}
\begin{theorem}\label{thm:seven}
The map $\wt f_7$ is a closed immersion meeting $M_{0,17}$. The divisor
$D_h$ on $\oM_{0,17}$ is F-nef and $\deg\wt f_7^*D_h=-1$.
\end{theorem}
\end{samepage}

\begin{proof}
We use \eqref{eq:contactsstar} with $d=3$. Since $h$ vanishes on the
singletons and the pairs of $V$, only $\psi_*$ and the sixteen blocks
contribute, and
\[
   \deg\wt f_7^*D_h=3\cdot37-16\cdot7=-1.
\]
For the F-inequalities name the flags so that $D$ contains $*$. Then
$A,B,C$ are subsets of $V$ and $h(D)=h(ABC)$ by symmetry.
By Lemma~\ref{lem:ftest} it remains to check that
\begin{equation}\label{seven:test}
   g(ABC)+g(A)+g(B)+g(C)-g(AB)-g(AC)-g(BC)\ge0 .
\end{equation}
Invertible linear substitutions in $S,T$ over $\bF_7$ permute the blocks
and preserve $g$. For each orbit of subsets of $V$ of size at least three
we therefore partition one representative $U=ABC$ into three nonempty parts.
The program \file{p7/check.py} gives values between $0$ and $18$.

Forgetting $*$ gives back $f_7$, a closed immersion by
Proposition~\ref{prop:immersion}. Since the forgetful morphism is
separated, $\wt f_7$ is also a closed immersion. It meets the interior
since the section at infinity is disjoint from the other sections.
\end{proof}

\section{Odd prime powers \texorpdfstring{$q\ge 11$, $n=2(q+1)$}{q at least 11, n = 2(q+1)}}\label{sec:odd}

We return to the full paired power curve $f_q$ and the notation of
Section~\ref{sec:paired} to prove Theorem~\ref{thm:odd}. In \S\ref{ss:Dr}
$q\ge7$ is an odd prime power, and from \S\ref{sec:uniform} on $q\ge11$.

The divisor of Theorem~\ref{thm:odd} is constructed in two steps. In
\S\ref{ss:Dr} we study the distance function $r$ of the system of centers formed
by the blocks and their complements, all of radius $\kk$. The divisor $D_r$ is F-nef and has
degree zero on $f_q$. We give four families of four-partitions covering all equality
cases of the F-inequality for $r$ (Proposition~\ref{prop:Dr}). Then we put
\[
   h=M\,r-g,
\]
where $M$ is a large integer and $g$ is an integer-valued function, the \emph{correction},
with $0\le g\le M/3$, which vanishes on singletons and pairs and has $g(H)=1$ for every
block $H$. Then $\deg f_q^*D_h=-n$. Since $g$ is small compared with $M$, the F-inequalities for
$h$ follow from those for $r$, except where the latter are equalities. There they become
inequalities for $g$. In \S\ref{sec:uniform} the correction is defined by a weighted
family $\cT$ of sets of labels. For $q>25$ and $q=19,23$ one family works uniformly
(Theorem~\ref{thm:uniform}), because of an incidence property of the blocks
(Proposition~\ref{prop:four}). The cases $q=25,17$ need other families
(\S\ref{sec:weights}), and for $q=13,11$ the correction is given by a table
(\S\ref{sec:small}).

\subsection{The divisor \texorpdfstring{$D_r$}{D\_r}}\label{ss:Dr}

\subsubsection{Centers, entries, and costs}\label{ss:entries}
If $H$ is a block of direction $z$, its complement is the union of the
other block of $z$ and the zero pair $\Pi_z$. Let $\cZ$ consist of the blocks
and their complements. Thus each direction gives
four members of $\cZ$, two \emph{small} ones with $2\kk-1$ labels (the blocks)
and two \emph{large} ones with $2\kk+1$ labels (their complements).
In all $\abs{\cZ}=2n$. The members of $\cZ$, with radius $\kk$, together with the
trivial centers $\emptyset$ and $V$, with radius zero, form a system of centers in the
sense of \S\ref{ss:centers}. In this section we call only the members of $\cZ$
\emph{centers}. By Lemma~\ref{lem:blocks}(2), two blocks of different directions have symmetric difference of size
$2q-2d=2\kk$, and complementing one of two sets replaces the size of the symmetric difference by
$n$ minus itself. Hence
\begin{equation}\label{eq:distance}
   \abs{Z\symd W}=2\kk\qquad\text{for centers $Z,W$ of different directions.}
\end{equation}

Let $r$ be the distance function of this system, with all weights one:
\begin{equation}\label{eq:r}
   r(I)=\min\Bigl\{\abs I,\ \abs{I\cc},\ \min_{Z\in\cZ}\bigl(\kk+\abs{I\symd Z}\bigr)\Bigr\}.
\end{equation}
We give names to the terms of this minimum. Let $\{I,I\cc\}$ be a split. Its
\emph{entries}, each with a \emph{cost} $c$, are the following.
\begin{itemize}
\item The \emph{ordinary entry} at a side $Y\in\{I,I\cc\}$ has cost $\abs Y$.
\item The \emph{center entry} of $I$ at $Z\in\cZ$ has cost $\kk+\abs{I\symd Z}$. We call
$I\symd Z$ its \emph{error set}.
\end{itemize}
The center entry of $I$ at $Z$ and the center entry of $I\cc$ at $Z\cc$ have the same cost
and the same error set, and we identify them. Thus a split has two ordinary entries and $2n$ center
entries, and $r(I)$ is the least cost of an entry of $\{I,I\cc\}$.

\begin{lemma}\label{lem:rbasic}
We have $r(\{i\})=1$ for every label $i$, $r(\{i,j\})=2$ for $i\ne j$, and
$r(H)=\kk$ for every block $H$. In each of these cases the entry of minimal cost is unique. It
is the ordinary entry at the singleton or at the pair, and the center entry at $H$,
respectively. Consequently $\deg f_q^*D_r=0$.
\end{lemma}

\begin{proof}
A center entry of a split with $1\le\abs I\le2$ costs at least $\kk+(2\kk-1)-2>2$, and the
ordinary entry at $I\cc$ costs more than $\abs I$. For a block $H$, the center entry at $H$ costs $\kk$, the two
ordinary entries cost $2\kk\pm1$, and the center entry at $Z\ne H$ costs more than $\kk$. Now
\eqref{eq:paireddegree} gives
\[
   \deg f_q^*D_r=n\kk+(q+1)\,d\cdot2-qn=n(\kk+d-q)=0.\qedhere
\]
\end{proof}

The comparison with the ordinary entries limits how far a set can be from a center of minimal cost.

\begin{lemma}\label{lem:close}
If the center entry of $I$ at $Z$ has minimal cost among the entries of $\{I,I\cc\}$, then
\begin{equation}\label{eq:close}
  \abs{Z\setminus I}\le\frac{\abs Z-\kk}2\le\frac{\kk+1}2,\qquad
  \abs{I\setminus Z}\le\frac{\abs{Z\cc}-\kk}2\le\frac{\kk+1}2 .
\end{equation}
\end{lemma}

\begin{proof}
We have $\abs I=\abs Z-\abs{Z\setminus I}+\abs{I\setminus Z}$, so the inequality
$\kk+\abs{I\setminus Z}+\abs{Z\setminus I}\le\abs I$ is the first claim. The second follows by
passing to complements.
\end{proof}

\subsubsection{Comparing costs}\label{ss:costs}
Fix a four-partition $A,B,C,D$. For each of the three pair splits fix
an entry of minimal cost. We call the three chosen
entries the \emph{pair entries} and denote their total cost by $c_{\rm pairs}$.
For each split $\{X,X\cc\}$ with $X=A,B,C,D$ we will choose a \emph{flag entry}, and we
denote the total cost of the four flag entries by $c_{\rm flags}$. Thus
\begin{equation}\label{eq:costsums}
   c_{\rm pairs}=r(AB)+r(AC)+r(BC),\qquad c_{\rm flags}\ge r(A)+r(B)+r(C)+r(D),
\end{equation}
with equality on the right if and only if each of the four flag entries has minimal cost
among the entries of its split.

Each pair entry is ordinary or a center entry, and we distinguish cases by the number of center
entries. Two centers of the same direction either contain different blocks or contain the
same block. In the latter case one of them contains the other, and we call them
\emph{nested}. For two centers $Z,W$ of different directions we divide $V$ into the four
\emph{cells}
\[
   R=Z\cap W,\qquad S=Z\cc\cap W\cc,\qquad P=Z\setminus W,\qquad Q=W\setminus Z .
\]

\begin{lemma}[Cost comparisons]\label{lem:costs}
After renaming the flags, the pair entries are as in one of the following seven cases. In
each case the indicated flag entries satisfy $c_{\rm flags}\le c_{\rm pairs}$. More precisely:
\begin{enumerate}
\item[\textup{(i)}] The pair entries are the ordinary entries at $AB$, $AC$, $AD$. For the
ordinary flag entries at $A,B,C,D$ one has $c_{\rm pairs}-c_{\rm flags}=2\abs A>0$.
\item[\textup{(ii)}] The pair entries are the ordinary entries at $AB$, $AC$, $BC$. For the
ordinary flag entries at $A$, $B$, $C$ and, for the flag $D$, at $D\cc=ABC$ one has
$c_{\rm pairs}=c_{\rm flags}$.
\item[\textup{(iii)}] The pair entries are the center entry of $AB$ at a center $Z$ and the
ordinary entries at $BC$ and $BD$. For the center entry of $A$ at $Z$ and the ordinary entries
at $B,C,D$ one has $c_{\rm pairs}-c_{\rm flags}=2\abs{B\setminus Z}$.
\item[\textup{(iv)}] The pair entries are three center entries. For the ordinary flag
entries at $A,B,C,D$ one has $c_{\rm pairs}>c_{\rm flags}$.
\item[\textup{(v)}] The pair entries are the center entries of $AB$ at $Z$ and of $AC$ at
$W$ and the ordinary entry at $BC$, where $Z,W$ have the same direction and contain
different blocks. For the ordinary flag entries at $A,B,C,D$ one has
$c_{\rm pairs}>c_{\rm flags}$.
\item[\textup{(vi)}] The pair entries are as in \textup{(v)}, but $Z\subseteq W$ are nested.
For the center entry of $A$ at $Z$, the center entry of $ABC$ at $W$, which is an entry of
the split $\{D,D\cc\}$, and the ordinary entries at $B$ and $C$ one has
$c_{\rm pairs}-c_{\rm flags}=2\abs{B\cap(W\setminus Z)}$.
\item[\textup{(vii)}] The pair entries are as in \textup{(v)}, but $Z,W$ have different
directions. For the ordinary flag entries at $A,B,C,D$ one has $c_{\rm pairs}\ge c_{\rm flags}=n$,
with equality if and only if
\begin{equation}\label{eq:tie}
   R\subseteq A,\qquad S\subseteq D,\qquad B\subseteq P,\qquad C\subseteq Q .
\end{equation}
\end{enumerate}
In cases \textup{(v)--(vii)} one has
\begin{equation}\label{eq:twocost}
   c_{\rm pairs}=2\kk+\abs{AB\symd Z}+\abs{AC\symd W}+\abs{BC}\ \ge\ 2\kk+\abs{Z\symd W}.
\end{equation}
\end{lemma}

The condition \eqref{eq:tie} says that the labels of $R$ lie in $A$, those of $S$ in $D$,
those of $P$ in $A$, $B$ or $D$, and those of $Q$ in $A$, $C$ or $D$.
We call a four-partition satisfying \eqref{eq:tie} a \emph{tie} for the centers $Z,W$.

\begin{proof}
\emph{No center entry.}
The three sides at which the entries are taken are unions of two flags, one from each of the three
pair splits. After renaming the flags they are either $AB,AC,AD$ or $AB,AC,BC$.
In the first case $c_{\rm pairs}=n+2\abs A$, and the ordinary entries of the flags at $A,B,C,D$ have
total cost $n$.
In the second case both total costs equal $2\abs{ABC}$.

\emph{One center entry.}
Let the center entry belong to the split $\{AB,CD\}$. A side of $\{AC,BD\}$ and a side of
$\{AD,BC\}$ have exactly one flag in common, and after renaming we may assume that the ordinary
entries are at $BC$ and $BD$ and that the center entry is the entry of $AB$ at a center $Z$. For
the flag entries of \textup{(iii)},
\[
   c_{\rm pairs}-c_{\rm flags}=\abs{AB\symd Z}-\abs{A\symd Z}+\abs B
      =\abs{B\setminus Z}-\abs{B\cap Z}+\abs B=2\abs{B\setminus Z} .
\]

\emph{Three center entries.}
Let them be the entries of $AB$, $AC$, $BC$ at centers $Z_1,Z_2,Z_3$. The symmetric difference of
$AB$, $AC$, $BC$ is empty, so
\[
  \abs{AB\symd Z_1}+\abs{AC\symd Z_2}+\abs{BC\symd Z_3}\ \ge\ \abs{Z_1\symd Z_2\symd Z_3}.
\]
A center contains exactly one label of every pair other than the zero pair of its direction. Hence
$Z_1\symd Z_2\symd Z_3$ contains exactly one label of each pair that is not the zero pair of one of
the three directions, and has at least $q-2$ elements. So $c_{\rm pairs}\ge3\kk+q-2=5\kk-3>n$, while
the four ordinary entries at the flags cost $n$.

\emph{Two center entries.}
Name the two flags of the side of the ordinary entry $B$ and $C$. The other two pair splits
are $\{AB,CD\}$ and $\{AC,BD\}$, and their center entries can be written as entries of $AB$ at
a center $Z$ and of $AC$ at a center $W$. The symmetric difference of $AB\symd Z$, $AC\symd W$ and $BC$ is $Z\symd W$, which gives
\eqref{eq:twocost}.

If $Z,W$ contain the two different blocks of a direction, then $Z\symd W$
contains both blocks, so $c_{\rm pairs}\ge2\kk+2q>n$, the cost of the ordinary entries at the flags.

Let $Z,W$ be nested. Interchanging $B$ and $C$, and $Z$ and $W$, if necessary, we may assume $Z\subseteq W$. Then
$\abs{W\setminus Z}\le2$. Adding
$B$ to $A$ changes the distance to $Z$ by $\abs{B\setminus Z}-\abs{B\cap Z}$, and adding $B$ to
$AC$ changes the distance to $W$ by $\abs{B\setminus W}-\abs{B\cap W}$. Therefore, for the flag
entries of \textup{(vi)},
\[
  c_{\rm pairs}-c_{\rm flags}=\abs{B\setminus Z}-\abs{B\cap Z}-\abs{B\setminus W}+\abs{B\cap W}
        =2\abs{B\cap(W\setminus Z)} .
\]

Finally let $Z,W$ have different directions. By \eqref{eq:distance} and
\eqref{eq:twocost}, $c_{\rm pairs}\ge4\kk=n$, the cost of the ordinary entries at the flags
$A,B,C,D$.
Equality in \eqref{eq:twocost} means that $AB\symd Z$, $AC\symd W$ and $BC$ are pairwise disjoint.
Their union is then $Z\symd W=P\cup Q$. Consider a label $x$ and suppose equality holds. If
$x\in R$, then $x$ lies in none of the three sets, so $x\in AB\cap AC=A$. If $x\in S$, then
$x\notin AB\cup AC\cup BC$, so $x\in D$. If $x\in P$, then $x$ lies in exactly one of the three
sets. If $x$ is in $BC$, then $x\in AB$ and so $x\in B$. If $x$ is in $AB\symd Z$, then $x\notin AB\cup BC$ and
$x\in D$. If $x$ is in $AC\symd W$, then $x\in AC$, $x\notin BC$ and $x\in A$. So $x\notin C$. The cell
$Q$ is treated in the same way. Conversely, if \eqref{eq:tie} holds, then
$AB\symd Z=(A\cap Q)\cup(D\cap P)$, $AC\symd W=(A\cap P)\cup(D\cap Q)$ and
$BC=(B\cap P)\cup(C\cap Q)$, which are disjoint.
\end{proof}

\begin{proposition}\label{prop:Dr}
Let $q\ge7$ be an odd prime power.
\begin{enumerate}
\item The divisor $D_r$ is F-nef, and $\deg f_q^*D_r=0$.
\item Call a four-partition $A,B,C,D$ \emph{critical} if
\[
   r(AB)+r(AC)+r(BC)=r(A)+r(B)+r(C)+r(D).
\]
For a critical four-partition and any choice of pair entries of minimal cost, one of the
cases \textup{(ii)}, \textup{(iii)}, \textup{(vi)}, and \textup{(vii)} of
Lemma~\ref{lem:costs} occurs after renaming the flags, and the flag entries indicated there
have minimal cost and satisfy $c_{\rm flags}=c_{\rm pairs}$. In particular, up to renaming
the flags, the following four families cover all critical four-partitions.
\begin{enumerate}
\item[\textup{(a)}] $r(ABC)=\abs{ABC}$. (No center entry.)
\item[\textup{(b)}] There is a center $Z$ with $r(A)=\kk+\abs{A\symd Z}$ and $B\subseteq Z\setminus A$.
(One center entry.)
\item[\textup{(c)}] There are nested centers $Z\subseteq W$ with $r(A)=\kk+\abs{A\symd Z}$ and
$r(ABC)=\kk+\abs{ABC\symd W}$. (Two center entries, nested.)
\item[\textup{(d)}] The partition is a tie for two centers of different directions, in the sense of
\eqref{eq:tie}. (Two center entries, different directions.)
\end{enumerate}
\end{enumerate}
\end{proposition}

\begin{proof}
By \eqref{eq:costsums} and Lemma~\ref{lem:costs}, for every four-partition
\[
   r(A)+r(B)+r(C)+r(D)\le c_{\rm flags}\le c_{\rm pairs}=r(AB)+r(AC)+r(BC).
\]
This is \eqref{eq:fineq} for $r$. The degree was computed in Lemma~\ref{lem:rbasic}.

If the partition is critical, both inequalities are equalities. The second equality excludes
the cases (i), (iv), and (v), and the first one means that the four flag entries have minimal
cost. In case (ii) the ordinary entry at $ABC$ has minimal cost, which is (a). In case (iii)
we have $B\subseteq Z$ and the center entry of $A$ at $Z$ has minimal cost, which is (b). In
case (vi) the center entries of $A$ at $Z$ and of $ABC$ at $W$ have minimal cost, which
is (c). In case (vii) the partition is a tie for $Z,W$, which is (d).
\end{proof}

The converse need not hold. For instance, let $A,D$ be the two blocks of
one direction and $B,C$ the two singletons of its zero pair. Then (c) holds
with $Z=A$ and $W=ABC$. But $r(AB)=r(AC)=\kk+1$ and $r(BC)=2$, so the
F-inequality for $r$ is strict, with difference $2$.

\subsection{The correction and the uniform construction}\label{sec:uniform}

From now on $q\ge11$. We construct, for every odd
prime power $q$ to which Proposition~\ref{prop:four} below applies, an F-nef divisor $D_h$ with
$\deg f_q^*D_h=-n$. The divisor depends on a weighted family of sets of labels. For the
uniform construction we use all intersections of two blocks of different directions,
with weights one. The preliminary lemmas allow general families, which will be needed for $q=17$ and $q=25$
in \S\ref{sec:weights}.

\subsubsection{Corrections and the function \texorpdfstring{$h$}{h}}\label{ss:corrections}
Let $\cE$ be the family of all sets $H\cap H'$, where $H,H'$ are blocks of different directions.
Its members have $d=\kk-1$ labels. In this subsection $\cT$ is a finite family of subsets of
$V$, each with a positive integer weight $w_T$, such that
\begin{equation}\label{eq:Tsize}
   \abs T\ge d\qquad\text{for all }T\in\cT .
\end{equation}
A set $T$ \emph{crosses} a center $Z$ if it meets both $Z$ and $Z\cc$. For a center $Z$ and
$I\subseteq V$ define
\begin{equation}\label{eq:indicator}
   p_Z^T(I)=\begin{cases}1&\text{if $T$ crosses $Z$ and }\bigl(T\cap Z\cap I=\emptyset\text{ or }T\setminus Z\subseteq I\bigr),\\
                 0&\text{otherwise.}\end{cases}
\end{equation}
We call $T\cap Z\cap I=\emptyset$ the \emph{first condition} and $T\setminus Z\subseteq I$ the
\emph{second condition} of $p_Z^T(I)$. In terms of the error set $I\symd Z$ of the
center entry of $I$ at $Z$, the first condition says that $T\cap Z\subseteq I\symd Z$ and the
second that $T\setminus Z\subseteq I\symd Z$. Thus $p_Z^T(I)=1$ if and only if $T$ has labels on both
sides of $Z$ and the error set contains all labels of $T$ on one of the two sides. Since
$I\cc\symd Z\cc=I\symd Z$, it follows that $p^T_{Z\cc}(I\cc)=p^T_Z(I)$.

We attach to every entry of a split $\{I,I\cc\}$ a \emph{correction} $\gamma$, a nonnegative
integer.
\begin{center}
\begin{tabular}{@{}lll@{}}
\toprule
entry&cost $c$&correction $\gamma$\\\midrule
ordinary, at a side $Y\in\{I,I\cc\}$&$\abs Y$&$\displaystyle\sum_{T\in\cT,\ T\subseteq Y}w_T$\\[10pt]
center, at $Z\in\cZ$&$\kk+\abs{I\symd Z}$&$\displaystyle1+\sum_{T\in\cT}w_T\,p^T_Z(I)$\\
\bottomrule
\end{tabular}
\end{center}
The center entry of $I$ at $Z$ and the center entry of $I\cc$ at $Z\cc$ have
the same correction. Put
\begin{equation}\label{eq:heights}
   M=3\Bigl(1+\sum_{T\in\cT}w_T\Bigr),\qquad h(I)=\min_{e}\bigl(M\,c(e)-\gamma(e)\bigr),
\end{equation}
the minimum being over all entries $e$ of the split $\{I,I\cc\}$. Every correction lies between
$0$ and $M/3$. Since costs are integers, the minimum is attained at an entry
of minimal cost. Hence, if we put
\begin{equation}\label{eq:g}
   g(I)=\max\bigl\{\gamma(e):\ e\text{ an entry of }\{I,I\cc\}\text{ with }c(e)=r(I)\bigr\},
\end{equation}
the largest correction among the entries of minimal cost, then
\begin{equation}\label{eq:hMr}
   h(I)=M\,r(I)-g(I),\qquad 0\le g(I)\le M/3 .
\end{equation}
The functions $g$ and $h$ are symmetric and integer valued. We call $g$ the
\emph{correction}.

\begin{lemma}\label{lem:hbasic}
The correction $g$ vanishes on singletons and pairs, and $g(H)=1$ for every block $H$.
Thus $h(\{i\})=M$ for every label $i$, $h(\{i,j\})=2M$ for $i\ne j$, and
$h(H)=M\kk-1$ for every block $H$. Consequently
\begin{equation}\label{eq:negative}
   \deg f_q^*D_h=-n .
\end{equation}
\end{lemma}

\begin{proof}
By Lemma~\ref{lem:rbasic} the only entry of minimal cost of a split with $1\le\abs I\le2$ is the
ordinary entry at $I$. It has correction zero
by \eqref{eq:Tsize}, as $d\ge5$. For a block $H$ the only entry of minimal cost is the center
entry at $H$. A set
crossing $H$ meets both $H$ and $H\cc$, so $p_H^T(H)=0$ for all $T$, and the correction is $1$. Now
\eqref{eq:paireddegree} gives
\[
   \deg f_q^*D_h=n(M\kk-1)+(q+1)\,d\cdot2M-qnM=nM(\kk+d-q)-n=-n.\qedhere
\]
\end{proof}

So everything depends on whether $D_h$ is F-nef, that is, on the inequalities \eqref{eq:fineq}.
By \eqref{eq:hMr} they are decided by the values of $r$, except for the critical
four-partitions of Proposition~\ref{prop:Dr}, where the values of $g$ decide.

\begin{lemma}\label{lem:principle}
Let $A,B,C,D$ be a four-partition.
\begin{enumerate}
\item If the partition is not critical, then \eqref{eq:fineq} holds for $h$.
\item Suppose that the partition is critical. For each of the three pair splits choose an
entry of minimal cost and, among these, one of largest correction. Let $\gamma_{\rm pairs}$ be
the total correction of these three pair entries. If there are flag entries of minimal cost
whose total correction $\gamma_{\rm flags}$ satisfies $\gamma_{\rm flags}\ge\gamma_{\rm pairs}$,
then \eqref{eq:fineq} holds for $h$.
\end{enumerate}
\end{lemma}

\begin{proof}
By \eqref{eq:hMr} and the choice of the pair entries, the left-hand side of \eqref{eq:fineq}
is $M(r(AB)+r(AC)+r(BC))-\gamma_{\rm pairs}$, and $\gamma_{\rm pairs}\le3\cdot M/3$. In
case (1), by Proposition~\ref{prop:Dr}(1) the sum of the values of $r$ on the pair splits
exceeds the sum of its values on the flags by at least one. Hence the left-hand side is at
least $M(r(A)+r(B)+r(C)+r(D))$, which is at least the right-hand side because $g\ge0$. In
case (2) the two sums of values of $r$ are equal, and by \eqref{eq:g} the sum of the values
of $g$ on the flags is at least $\gamma_{\rm flags}\ge\gamma_{\rm pairs}$. Hence the
right-hand side of \eqref{eq:fineq} is at most the left-hand side.
\end{proof}

From now on the pair entries are always chosen as in Lemma~\ref{lem:principle}(2), of
minimal cost and, among these, of largest correction. Thus
$\gamma_{\rm pairs}=g(AB)+g(AC)+g(BC)$. By Proposition~\ref{prop:Dr}(2), for a critical
four-partition the pair entries are, after renaming the flags, as in case (ii), (iii), (vi),
or (vii) of Lemma~\ref{lem:costs}, the flag entries indicated there have minimal cost, and
$c_{\rm flags}=c_{\rm pairs}$. We compare the corrections in these four cases, which
correspond to the types (a)--(d) of Proposition~\ref{prop:Dr}.

\subsubsection{Critical partitions of types \textup{(a)}, \textup{(b)}, and \textup{(c)}}\label{ss:nested}

\begin{lemma}[No center entry]\label{lem:nocenter}
In case \textup{(ii)} of Lemma~\ref{lem:costs} the flag entries indicated there satisfy
$\gamma_{\rm flags}\ge\gamma_{\rm pairs}$.
\end{lemma}

\begin{proof}
A set $T$ contributes $w_T$ to $\gamma_{\rm pairs}$
once for each of the sides $AB,AC,BC$ containing it. If it lies in one of them, it lies in $ABC$.
If it lies in two, say $AB$ and $AC$, it lies in $A$ and in $ABC$. It cannot lie in all three.
Hence $\gamma_{\rm flags}\ge\gamma_{\rm pairs}$.
\end{proof}

\begin{lemma}[One center entry]\label{lem:onecenter}
In case \textup{(iii)} of Lemma~\ref{lem:costs} suppose that $B\subseteq Z$ and that the
center entry of $A$ at $Z$ has minimal cost. Then the flag entries indicated there satisfy
$\gamma_{\rm flags}\ge\gamma_{\rm pairs}$.
\end{lemma}

\begin{proof}
By Lemma~\ref{lem:close}, $\abs B\le\abs{Z\setminus A}\le(\kk+1)/2<d$, so no $T\in\cT$ lies in $B$.
Since $B\subseteq Z$, the error set $A\symd Z$ is the union of the error set $AB\symd Z$ and
of $B$. Hence
\[
   p^T_Z(A)\ge p_Z^T(AB)\qquad\text{for all }T .
\]
The constants $1$ of the two center entries cancel. It remains to account for the sets $T$ lying
in $BC$ or in $BD$. No $T$ lies in both. If $T\subseteq C$ or $T\subseteq D$, it is counted
at that flag. Otherwise, say, $T\subseteq BC$ and $T$ meets both $B$ and $C$. Then $T$ meets
$Z$. It is not contained in $Z$, since $T\cap A=\emptyset$ and $\abs{Z\setminus A}<d\le\abs T$.
So $T$ crosses $Z$, and $p^T_Z(A)=1$ because $T\cap A=\emptyset$, while $p^T_Z(AB)=0$. Indeed,
$T\cap Z\cap AB\supseteq T\cap B\ne\emptyset$, and $T\setminus Z$ is a nonempty subset of $C$.
Thus the center entry of $A$ gains $w_T$, and $\gamma_{\rm flags}\ge\gamma_{\rm pairs}$.
\end{proof}

\begin{lemma}[Nested centers]\label{lem:nested}
Assume $q\ge17$. In case \textup{(vi)} of Lemma~\ref{lem:costs} suppose that $B$ misses
$W\setminus Z$ and that the center entries of $A$ at $Z$ and of $ABC$ at $W$ have minimal
cost. Then the flag entries indicated there satisfy $\gamma_{\rm flags}\ge\gamma_{\rm pairs}$.
\end{lemma}

\begin{proof}
Since the two center entries of the flags have minimal cost, Lemma~\ref{lem:close} gives
\begin{equation}\label{eq:nestedclose}
  \abs{Z\setminus A}\le\frac{\kk+1}2,\qquad\abs{ABC\setminus W}\le\frac{\kk+1}2 .
\end{equation}
Since $\kk\ge9$, both bounds are smaller than $d-2$. The constants of the center entries cancel,
and we have to show that for every $T\in\cT$
\begin{equation}\label{eq:nestedgoal}
   N_T+\ind\{T\subseteq B\}+\ind\{T\subseteq C\}\ \ge\ \ind\{T\subseteq BC\},
\end{equation}
where
\[
   N_T=p_Z^T(A)+p_W^T(ABC)-p_Z^T(AB)-p_W^T(AC).
\]

\emph{Step 1. $N_T\ge0$ if $T$ crosses both $Z$ and $W$.} Add the labels of $B$ one at a
time, simultaneously to $A$ and to $AC$. We show that at each step the change of $p^T_W$ (along the
sets growing from $AC$ to $ABC$) is at least the change of $p_Z^T$ (along the sets growing from
$A$ to $AB$). Let $b$ be the label added, and let $I\subseteq I'$ be the sets before the step on
the two sides. If $b\notin T$ nothing changes. Otherwise $b\in T\cap Z$ or $b\in T\setminus W$.

If $b\in T\cap Z$, then also $b\in T\cap W$, and on both sides the indicator can only decrease,
namely when its first condition was true and its second condition is false. Suppose $p_W^T$
decreases. Then no label of $T\cap W$ was in $I'$, and some label of $T\setminus W$ is missing
from $I'\cup\{b\}$. Hence no label of $T\cap Z$ was in $I$ and some label of $T\setminus Z$ is
missing from $I\cup\{b\}$, so $p_Z^T$ decreases as well.

If $b\in T\setminus W$, then also $b\in T\setminus Z$, and the indicators can only increase,
namely when the first condition is false and the second becomes true. Suppose $p^T_Z$ increases.
Then some label of $T\cap Z$ is in $I$, and all labels of $T\setminus Z$ other than $b$ are in
$I$. Hence some label of $T\cap W$ is in $I'$ and all labels of $T\setminus W$ other than $b$ are
in $I'$, so $p_W^T$ increases as well.

\emph{Step 2. $N_T=0$ if $T$ does not cross both.} Suppose $T$ crosses $Z$ but not $W$.
Then $T\subseteq W$ and $p_W^T=0$. At least $d-2$ labels of $T$ lie in $Z$, more than
$\abs{Z\setminus A}$, so $T\cap Z\cap A\ne\emptyset$ and the first condition of $p_Z^T$ fails for
$A$ and for $AB$. The second condition, $T\setminus Z\subseteq I$, has the same truth value for
$A$ and $AB$, because $T\setminus Z\subseteq W\setminus Z$ and $B$ misses $W\setminus Z$. So
$p_Z^T(A)=p_Z^T(AB)$. Suppose $T$ crosses $W$ but not $Z$. Then $T\cap Z=\emptyset$, $p_Z^T=0$,
and at least $d-2$ labels of $T$ lie outside $W$, more than $\abs{ABC\setminus W}$, so the
second condition of $p^T_W$ fails for $ABC$ and $AC$. The first, $T\cap W\cap I=\emptyset$, has
the same truth value for both, since $T\cap W\subseteq W\setminus Z$. If $T$ crosses neither
center, all four terms vanish.

\emph{Step 3. $N_T\ge1$ if $T\subseteq BC$ and $T$ meets both $B$ and $C$.} By
\eqref{eq:nestedclose},
\[
   \abs{W\setminus A}\le\frac{\kk+1}2+2<d,\qquad\abs{ABC\setminus Z}\le\frac{\kk+1}2+2<d .
\]
As $T$ misses $A$ and lies in $ABC$, it is contained neither in $W$ nor in $Z\cc$. So $T$ crosses
both centers. We have $p_Z^T(A)=1$, since $T\cap A=\emptyset$, and $p^T_W(ABC)=1$, since
$T\subseteq ABC$. It remains to see that $p_Z^T(AB)$ and $p_W^T(AC)$ are not both $1$. They would
require
\[
  \bigl(T\cap B\subseteq Z\cc\ \text{ or }\ T\cap C\subseteq Z\bigr)\quad\text{and}\quad
  \bigl(T\cap C\subseteq W\cc\ \text{ or }\ T\cap B\subseteq W\bigr).
\]
Taking the first alternative in each pair gives $T\cap Z=\emptyset$, and taking the second in
each pair gives $T\subseteq W$. Both cases are excluded. Combining the two conditions on
$T\cap B$ gives $T\cap B\subseteq W\setminus Z$, hence $T\cap B=\emptyset$. Combining the two
conditions on $T\cap C$ gives $T\cap C\subseteq Z\setminus W=\emptyset$.

Steps 1--3 prove \eqref{eq:nestedgoal} since a set $T\subseteq BC$ lies in $B$, or in $C$, or is as in
Step~3.
\end{proof}

\subsubsection{Critical partitions of type \textup{(d)}}\label{ss:different}
This is the case in which the family $\cT$ matters. Let $A,B,C,D$ be a tie for centers
$Z,W$ of different directions, with cells $R,S,P,Q$.
Consider the center entries of $AB$ at $Z$ and of $AC$ at $W$
and the ordinary entry at $BC$. Subtracting their total correction from that
of the ordinary entries at the four flags gives $\sum_Tw_T\ell_T-2$, where
\begin{equation}\label{eq:loss}
   \ell_T=\sum_{X\in\{A,B,C,D\}}\ind\{T\subseteq X\}-\ind\{T\subseteq BC\}-p_Z^T(AB)-p^T_W(AC).
\end{equation}
If these three entries are the pair entries, then by Lemma~\ref{lem:principle} the F-inequality
\eqref{eq:fineq} follows from
\begin{equation}\label{eq:margin}
   \sum_{T\in\cT}w_T\,\ell_T\ \ge2 .
\end{equation}
Indeed, if the partition is critical, the ordinary entries at the four flags have
minimal cost by Proposition~\ref{prop:Dr}(2).
Here it matters that among entries of minimal cost we have chosen
one of largest correction on each pair split.
The next lemma describes $\ell_T$. It concerns arbitrary nonempty sets $T$.

\begin{lemma}\label{lem:loss}
Let $A,B,C,D$ be a tie for $Z,W$, and let $T\subseteq V$ be nonempty.
\begin{enumerate}
\item $\ell_T\ge-1$.
\item If $T\subseteq R$ or $T\subseteq S$, then $\ell_T=1$.
\item If $\ell_T<0$, then $T$ crosses both $Z$ and $W$, and $T\cap R=\emptyset$ or
$T\cap S=\emptyset$.
\item Suppose $T$ crosses both centers. If $T\cap R=\emptyset\ne T\cap S$, then $\ell_T<0$ if and
only if $T\cap P\subseteq D$ or $T\cap Q\subseteq D$. If $T\cap S=\emptyset\ne T\cap R$, then
$\ell_T<0$ if and only if $T\cap P\subseteq A$ or $T\cap Q\subseteq A$.
\end{enumerate}
\end{lemma}

\begin{proof}
(2) follows from \eqref{eq:tie} since such a $T$ lies in $A$ or $D$, crosses neither center and is
not in $BC$.

Suppose $T$ crosses $Z$ but not $W$. If $T\subseteq W$, then $T\cap Z\subseteq R\subseteq A$ is
nonempty, so the first condition of $p_Z^T(AB)$ fails. Also $T\setminus Z\subseteq Q$, whose
labels are in $A$, $C$ or $D$, so the second condition means $T\setminus Z\subseteq A$, that is,
$T\subseteq A$. If $T\subseteq W\cc$, then $T\setminus Z\subseteq S\subseteq D$ is nonempty, the
second condition fails, and the first means $T\cap Z\subseteq D$, that is, $T\subseteq D$. In both
cases $p_Z^T(AB)\le\ind\{T\subseteq A\}+\ind\{T\subseteq D\}$ and $p_W^T(AC)=0$. Moreover, if
$T\subseteq BC$, then $T\subseteq C$ in the first case and $T\subseteq B$ in the second, since
$B\subseteq P$ and $C\subseteq Q$. So $\ell_T\ge0$. The same holds if $T$ crosses $W$ but not
$Z$. If $T$ crosses neither center, it lies in one cell, the indicators $p$ vanish, and a set in
$BC$ lies in $B$ or in $C$. Again $\ell_T\ge0$.

Now let $T$ cross both centers. Since $R\subseteq A$, $S\subseteq D$, and the labels of $P$ are in
$A,B,D$ and those of $Q$ in $A,C,D$,
\begin{align*}
  p_Z^T(AB)=1&\iff\bigl(T\cap R=\emptyset\text{ and }T\cap P\subseteq D\bigr)\text{ or }
                    \bigl(T\cap S=\emptyset\text{ and }T\cap Q\subseteq A\bigr),\\
  p_W^T(AC)=1&\iff\bigl(T\cap R=\emptyset\text{ and }T\cap Q\subseteq D\bigr)\text{ or }
                    \bigl(T\cap S=\emptyset\text{ and }T\cap P\subseteq A\bigr).
\end{align*}
If $T$ meets both $R$ and $S$, both indicators vanish and $T\not\subseteq BC$, so $\ell_T\ge0$.
This proves (3). If $T$ misses $R$ or $S$, it meets both $P$ and $Q$, because it crosses both
centers. Statement (4) follows from the displayed equivalences. In the first case, for instance,
only the first alternatives can hold, $T\not\subseteq BC$, and $T\subseteq D$ if and only if both
alternatives hold.

It remains to prove (1) when $T$ crosses both centers. If both indicators equal $1$, then
either the first alternative holds in each pair and $T\subseteq D$, or the second holds in
each pair and $T\subseteq A$. The mixed combinations would force $T\cap P=\emptyset$ or
$T\cap Q=\emptyset$. So
in this case $\ell_T=1-2$. If $T\subseteq BC$, then $T\cap P\subseteq B$ and $T\cap Q\subseteq C$
are nonempty and no alternative holds, so $\ell_T=-1$. In all other cases at most one term of
\eqref{eq:loss} is negative.
\end{proof}

We summarize the results of this subsection so far.

\begin{proposition}\label{prop:criterion}
Let $q\ge17$ be an odd prime power and let $\cT$ be a weighted family satisfying \eqref{eq:Tsize}.
Suppose that for all centers $Z,W$ of different directions and every tie $A,B,C,D$ for $Z,W$ such
that
\begin{equation}\label{eq:tiecosts}
\begin{gathered}
   r(AB)=\kk+\abs{AB\symd Z},\qquad r(AC)=\kk+\abs{AC\symd W},\\
   r(BC)=\abs{BC},\qquad r(X)=\abs X\ \ (X=A,B,C,D)
\end{gathered}
\end{equation}
one has
\begin{equation}\label{eq:tiegoal}
   g(A)+g(B)+g(C)+g(D)\ \ge\ 2+\sum_{T\in\cT}w_T\bigl(\ind\{T\subseteq BC\}+p_Z^T(AB)+p_W^T(AC)\bigr).
\end{equation}
Then $D_h$ is F-nef. For ties satisfying \eqref{eq:tiecosts},
\eqref{eq:margin} implies \eqref{eq:tiegoal}.
\end{proposition}

\begin{proof}
By Lemma~\ref{lem:principle}(1) it suffices to prove \eqref{eq:fineq} for critical
four-partitions. By Proposition~\ref{prop:Dr}(2), after renaming the flags the pair entries
are as in case (ii), (iii), (vi), or (vii) of Lemma~\ref{lem:costs}, and the flag entries
indicated there have minimal cost and satisfy $c_{\rm flags}=c_{\rm pairs}$. In case (iii)
this means that $B\subseteq Z$, and in case (vi) that $B$ misses $W\setminus Z$. Hence in
cases (ii), (iii), and (vi) we have $\gamma_{\rm flags}\ge\gamma_{\rm pairs}$ by
Lemmas~\ref{lem:nocenter}, \ref{lem:onecenter}, and~\ref{lem:nested}, and
Lemma~\ref{lem:principle}(2) applies.

In case (vii) the partition is a tie for $Z,W$. The three pair entries have minimal cost
by their choice, and the ordinary entries at the four flags have minimal cost. This is
\eqref{eq:tiecosts}. Now choose the flag entries of minimal cost
and largest correction. Their total correction is $g(A)+g(B)+g(C)+g(D)$, and
$\gamma_{\rm pairs}$ is the right-hand side of \eqref{eq:tiegoal}. Thus \eqref{eq:tiegoal}
gives $\gamma_{\rm flags}\ge\gamma_{\rm pairs}$ and
Lemma~\ref{lem:principle}(2) applies. Finally, under \eqref{eq:tiecosts}
the ordinary entry at each $X$ has minimal cost. Hence $g(X)$ is at
least its correction, proving the last assertion by \eqref{eq:loss}.
\end{proof}

\begin{remark}\label{rem:tiecosts}
In \eqref{eq:tiecosts} the first two equalities already imply
$r(X)=\abs X$ for every flag $X$. Indeed, take the sides $I,J$ of the first two
splits containing $X$, and let $U,U'$ be the corresponding centers,
complementing $Z,W$ as necessary. By Lemma~\ref{lem:close},
\[
   \abs{I\setminus U}\le\frac{3\kk-\abs U}{2},\qquad
   \abs{J\setminus U'}\le\frac{3\kk-\abs{U'}}{2}.
\]
Since $\abs{U\symd U'}=2\kk$ by \eqref{eq:distance}, we have
\[
   \abs X\le\abs{U\cap U'}+\abs{I\setminus U}+\abs{J\setminus U'}\le2\kk .
\]
For any center $Y$ at least one of $U,U'$ has direction different from
that of $Y$, say $U$. Again by \eqref{eq:distance},
\[
   \abs{X\cap Y}\le\abs{U\cap Y}+\abs{I\setminus U}
   \le\frac{\abs U+\abs Y-2\kk}{2}+\frac{3\kk-\abs U}{2}
   =\frac{\abs Y+\kk}{2}.
\]
Thus $\kk+\abs{X\symd Y}\ge\abs X$, and $\abs X\le n/2$ proves the claim.
\end{remark}

\subsubsection{Four prescribed signs}\label{sec:signs}
The only arithmetic input to the uniform construction is the
following incidence property of the blocks.

\begin{proposition}\label{prop:four}
Let $q$ be an odd prime power with $q>25$, or let $q\in\{19,23\}$. Choose at most four different
directions and one block of each. Then the chosen blocks have a common label.
\end{proposition}

By Lemma~\ref{lem:blocks}(2) two blocks of different directions always have $d$ common labels.
For four blocks the number of common labels is no longer constant, and it involves the number of
points of an elliptic curve. For $\lambda\in\bF_q\setminus\{0,1\}$ put
\[
   \Sigma_\lambda=\sum_{x\in\bF_q}\qc\bigl(x(x-1)(x-\lambda)\bigr),
\]
so that $q+1+\Sigma_\lambda$ counts the $\bF_q$-points of the smooth projective
curve $y^2=x(x-1)(x-\lambda)$, including the point at infinity. By Hasse's
theorem $\abs{\Sigma_\lambda}\le2\sqrt q$ \cite[Theorem~V.1.1]{silverman2009arithmetic}.
For Proposition~\ref{prop:four} the weaker bound $\abs{\Sigma_\lambda}\le(q+16)/4$
suffices. The following lemma is a form of Hasse's estimate.

\begin{lemma}\label{lem:cubic}
For every $\lambda\in\bF_q\setminus\{0,1\}$ and every integer $j\ge1$ one has
$j\abs{\Sigma_\lambda}\le q+j^2$. In particular, taking $j=4$ gives $\abs{\Sigma_\lambda}\le(q+16)/4$.
\end{lemma}

Indeed, Hasse's bound implies the inequalities of the lemma since
$2j\sqrt q\le q+j^2$. Conversely, $\Sigma_\lambda$ is even, being a sum of
$q-3$ signs. If $\Sigma_\lambda\ne0$, taking $j=\abs{\Sigma_\lambda}/2$ in the
lemma gives $\Sigma_\lambda^2\le4q$. Thus the lemma is equivalent to Hasse's bound for
these curves. For the convenience of the reader we give an elementary proof
of the lemma in Appendix~\ref{app:cubic}.

\begin{proof}[Proof of Proposition~\ref{prop:four}]
Adding directions if necessary, we may assume that there are exactly four, $z_1,\dots,z_4$. Let
$\mu_i\colon\Lam\to\bF_q$ be the evaluation $L\mapsto L(v_{z_i})$. These are four pairwise
nonproportional linear forms on the plane $\Lam$, and for signs $e_1,\dots,e_4\in\{1,-1\}$ we have
to find a label $L$ with $\qc(\mu_i(L))=e_i$ for all $i$. Let $\rho$ be the number of such labels.

The kernels of the $\mu_i$ are four points of the projective line $\bP(\Lam)$. Let $\bP(\Lam)'$ be
the set of the other $q-3$ points. Over each of them the two labels have
opposite values of all $\qc(\mu_i)$. Exactly one of them has $\qc(\mu_1)=e_1$, and it
has all four prescribed signs if and only if $\qc(\mu_1\mu_i)=e_1e_i$ for $i=2,3,4$. The
character of a form of even degree is a function on $\bP(\Lam)$, so
\[
   \rho=\sum_{\bP(\Lam)'}\ \frac18\prod_{i=2}^4\bigl(1+e_1e_i\,\qc(\mu_1\mu_i)\bigr).
\]
Expanding the product, and using $\qc(\mu_1^2)=1$ on $\bP(\Lam)'$, we find
\begin{equation}\label{eq:foursum}
  8\rho=(q-3)+\sum_{1\le i<j\le4}e_ie_j\sum_{\bP(\Lam)'}\qc(\mu_i\mu_j)
       +e_1e_2e_3e_4\sum_{\bP(\Lam)'}\qc(\mu_1\mu_2\mu_3\mu_4).
\end{equation}
\emph{The six pair sums.} Using $\mu_i,\mu_j$ as coordinates on $\Lam$ we see that
$\sum_{\bP(\Lam)}\qc(\mu_i\mu_j)=\sum_{y\in\bF_q}\qc(y)=0$. The sum over $\bP(\Lam)'$ omits two
points at which the summand need not vanish, the kernels of the other two forms. Hence each pair
sum is at most $2$ in absolute value.

\emph{The quartic sum.} The summand vanishes at the four omitted points. Choose a coordinate $x$ on
$\bP(\Lam)$ in which the four kernels are $\infty,0,1,\lambda$. Then
$\mu_1\mu_2\mu_3\mu_4$ becomes a constant multiple of $x(x-1)(x-\lambda)$ on the
affine line, and the quartic sum is $\pm \Sigma_\lambda$.

From \eqref{eq:foursum} and Lemma~\ref{lem:cubic},
\begin{equation}\label{eq:fourbound}
   \rho\ \ge\ \frac{q-3-12-(q+16)/4}{8}=\frac{3q-76}{32},
\end{equation}
which is positive for $q>25$.

\emph{The cases $q=19,23$.} Here $\qc(-1)=-1$, and the loss of $12$ in \eqref{eq:fourbound} can be
reduced to $4$. Fix a nondegenerate alternating form $\det$ on $\Lam$ and write
$\mu_i=\det(L_i,\cdot)$ with $L_i\in\Lam$. The kernel of $\mu_i$ is the point $[L_i]$. The
total of the six pair terms in \eqref{eq:foursum} equals $-\sum_{m=1}^4s_m$, where $s_m$ is the
value of $\sum_{i<j}e_ie_j\qc(\mu_i\mu_j)$ at the point $[L_m]$. Put
\[
   \epsilon_{ij}=e_ie_j\,\qc(\det(L_i,L_j)).
\]
Then $s_m$ is the sum of the three products of two of the three off-diagonal entries of the
$m$-th column of the matrix $(\epsilon_{ij})$, and so $s_m=3$ if these entries are equal and $s_m=-1$ otherwise. Since
$\qc(-1)=-1$, this matrix is skew-symmetric. Therefore at most one column has all its
off-diagonal entries equal to $1$, and at most one has them all equal to $-1$. Consequently
$\sum_ms_m\le3+3-1-1=4$, and
\[
   \rho\ \ge\ \frac{q-3-4-(q+16)/4}{8}=\frac{3q-44}{32}>0\qquad(q=19,23).\qedhere
\]
\end{proof}

\begin{remark}
Among odd prime powers $q\ge11$ the conclusion of Proposition~\ref{prop:four}
fails precisely for $q=11,13,17,25$. For $q=11,13$ take the directions
$\infty,0,1,c$ with $c=3,2$, respectively, and the usual representatives
$(0,1)$ and $(1,z)$. A label in all four blocks $H_z^+$ would have a
representative $L$ with $L(0,1)=1$, and then $x=L(1,0)$, $x+1=L(1,1)$ and $x+c=L(1,c)$
would all be nonzero squares. The first
two conditions leave only $x=3,4$ for $q=11$ and $x=3,9$ for $q=13$,
and in each case the third fails. For $q=17,25$ the exceptions are
described in \S\ref{sec:weights}. The conclusion also fails for $q=7,9$
in the range of Section~\ref{sec:paired}. Indeed, the $q-3$ points of
$\bP(\Lam)'$ give at most $q-3$ sign patterns up to simultaneous reversal,
whereas all eight are required.
\end{remark}

\subsubsection{The uniform construction}\label{ss:uniformthm}
\begin{theorem}\label{thm:uniform}
Let $q$ be as in Proposition~\ref{prop:four}. Take $\cT=\cE$ with all weights one
in \eqref{eq:heights}. Then $D_h$ is an integral F-nef divisor on $\oM_{0,2(q+1)}$ with
\[
   \deg f_q^*D_h=-2(q+1).
\]
\end{theorem}

\begin{proof}
The degree is given by Lemma~\ref{lem:hbasic}. By Proposition~\ref{prop:criterion} it suffices to
prove \eqref{eq:margin} for every tie $A,B,C,D$ for centers $Z,W$ of different directions. Let
$H_Z\subseteq Z$ and $H_W\subseteq W$ be the blocks contained in the two centers, and
$H'_Z\subseteq Z\cc$, $H'_W\subseteq W\cc$ the blocks contained in their complements. The sets
$H_Z\cap H_W\subseteq R$ and $H'_Z\cap H'_W\subseteq S$ belong to $\cE$, and each contributes $1$
to \eqref{eq:margin} by Lemma~\ref{lem:loss}(2).

We claim that $\ell_E\ge0$ for all $E\in\cE$. Suppose not. By Lemma~\ref{lem:loss}(3), $E$ crosses
$Z$ and $W$. Write $E=H_1\cap H_2$ with blocks $H_1,H_2$ of different directions. A block lies
entirely on one side of every center of its own direction, so the directions of $H_1,H_2$ differ
from those of $Z$ and $W$. By Proposition~\ref{prop:four}, applied to the four blocks
$H_1,H_2,H_Z,H_W$, the set $E$ meets $H_Z\cap H_W\subseteq R$. Applied to $H_1,H_2,H'_Z,H'_W$, it
shows that $E$ meets $S$. This contradicts Lemma~\ref{lem:loss}(3).
\end{proof}

\begin{example}
For $q=19$ the forty sections are $\pm(t-i)^9$, $i\in\bF_{19}$, and $\pm1$. The family $\cE$
consists of $4\binom{20}2=760$ different sets of nine labels, so $M=3\cdot761=2283$. The
coefficient of $D_h$ at each of the forty blocks is $h(H)=10M-1=22\,829$, at each of the twenty
zero pairs it is $2M=4566$, and the coefficient of each $-\psi_i$ is $M$. By
\eqref{eq:paireddegree},
\[
   \deg f_{19}^*D_h=40\cdot22\,829+20\cdot9\cdot4566-19\cdot40\cdot2283=-40 .
\]
Only these coefficients enter the degree. The remaining coefficients $h(I)$ are needed to make
the divisor F-nef.
\end{example}

\subsection{The cases \texorpdfstring{$q=25$ and $q=17$}{q = 25 and q = 17}}\label{sec:weights}

For $q=25$ and $q=17$ there are four blocks of different directions without a common label, and
the proof of Theorem~\ref{thm:uniform} breaks down because some $E\in\cE$ have $\ell_E=-1$ for some ties.
We keep the costs, the definition \eqref{eq:heights} of $h$ and the degree computation of
\S\ref{sec:uniform}, and change only the weighted family $\cT$. Since $\kk$ is $13$ and $9$,
respectively, Proposition~\ref{prop:criterion} applies, and only ties for centers of different
directions have to be examined. The incidences between the sets involved were determined by computer. They are
collected in Proposition~\ref{prop:incidences}, and the rest of the argument is by hand.

\subsubsection{The families}
Besides $\cE$ we use the following families.
\begin{itemize}
\item $\cK$ is the family of all sets $Z\cap W$, where $Z,W$ are large centers of different
directions. Its members have $d+2$ labels.
\item For $q=17$ only, $\cL$ is the family of all sets $H\setminus J$, where $H$ is a block and
$J\subset H$ is a set of four labels such that, among the $34$ members of $\cE$ contained in $H$,
exactly $2,10,12,10,0$ meet $J$ in $0,1,2,3,4$ labels, respectively. Its members have $13$ labels.
\end{itemize}
The family $\cT$ is the union of the families in the following table, with the indicated weights.
\begin{center}
\begin{tabular}{@{}ccrrr@{}}
\toprule
$q$&family&$\abs T$&number of sets&$w_T$\\\midrule
$25$&$\cE$&$12$&$1\,300$&$4\,000$\\
    &$\cK$&$14$&$1\,300$&$3$\\\midrule
$17$&$\cE$&$8$&$612$&$10^8$\\
    &$\cK$&$10$&$612$&$3$\\
    &$\cL$&$13$&$4\,896$&$10^4$\\\bottomrule
\end{tabular}
\end{center}
The sizes of the sets in the table give \eqref{eq:Tsize}. The values of $M$ in
\eqref{eq:heights} are
\[
\begin{aligned}
   M&=3(1+1300\cdot4003)=15\,611\,703 &&(q=25),\\
   M&=3(1+612\,(10^8+3)+4896\cdot10^4)=183\,746\,885\,511 &&(q=17).
\end{aligned}
\]

\begin{remark}
The weights are chosen so that the families can be treated in the order $\cE$, $\cL$, $\cK$. A
gain of one set in a family outweighs any loss in the families after it. Their sizes have no
other significance.
\end{remark}

\begin{theorem}\label{thm:weights}
Let $q=25$ or $q=17$, and let $h$ be defined by \eqref{eq:heights} with the weighted family $\cT$
above. Then $D_h$ is an integral F-nef divisor on $\oM_{0,2(q+1)}$ with $\deg f_q^*D_h=-2(q+1)$.
\end{theorem}

\subsubsection{The incidences}
Let $Z,W$ be centers of different directions, with cells $R,S,P,Q$ as in \S\ref{ss:costs}. The
\emph{trace} of a set on a cell is its intersection with the cell. We say that a set
\emph{crosses both} if it crosses $Z$ and $W$.

\begin{proposition}\label{prop:incidences}
Let $q=25$ or $q=17$. The families $\cE$, $\cK$ and, for $q=17$, $\cL$
have the numbers of members stated in the table. For all centers $Z,W$
of different directions the following holds.
\begin{enumerate}
\item[\textup{(C1)}] If one of $Z,W$ is small and the other large, every $E\in\cE$ crossing both
meets $R$ and $S$.
\item[\textup{(C2)}] Let $Z,W$ be small. Exactly twelve members of $\cE$ cross both and miss $R$. We
call them \emph{exceptional}. No member of $\cE$ crossing both misses $S$. The cell $S$ belongs to
$\cK$, and no member of $\cK$ crossing both misses $R$. If $K\in\cK$ crosses both and misses $S$,
and $E$ is exceptional, then $K\cap E\cap P\ne\emptyset$ and $K\cap E\cap Q\ne\emptyset$.
\item[\textup{(C3)}] Let $q=25$ and let $Z,W$ be small. For two different exceptional sets
$E,E'$, the sets $(E\cup E')\cap P$ and $(E\cup E')\cap Q$ have at least seven labels.
\item[\textup{(C4)}] Let $q=17$ and let $Z,W$ be small. The traces of the twelve exceptional sets on
$P$ are twelve different sets of three labels. The union of any three of them has at least five
labels, and exactly $24$ sets of four labels are unions of two of them. The same holds for $Q$. No
member of $\cL$ crossing both misses $S$, and the members of $\cL$ that cross both and miss $R$
have traces of five labels on $P$ and on $Q$.
\item[\textup{(C5)}] Let $q=17$, let $Z,W$ be small, and let $J_0\subset P$ be one of the $24$ sets
of four labels in \textup{(C4)}. Put $U=P\setminus J_0$, and for a family $\cA$ let
\[
   a_\cA=\#\{T\in\cA:\ T\subseteq S\cup J_0\},\qquad
   b_\cA=\#\{T\in\cA:\ T\text{ crosses }W\text{ and }T\setminus W\subseteq U\}.
\]
Then $(a_\cE,b_\cE,a_\cL,b_\cL)$ is $(1,1,0,1)$ or $(1,2,0,0)$. The same holds with the roles of
$Z,P$ and $W,Q$ interchanged.
\end{enumerate}
\end{proposition}

\begin{proof}
The programs \file{odd/q25.py} and \file{odd/q17.py} verify the
family sizes. For each pair of different directions they check (C1) for every choice of one
small and one large center and the applicable assertions of (C2)--(C5) for every choice of two
small centers. The tie argument below reduces the case of two large centers to that of two
small centers by complementing both.
\end{proof}

\subsubsection{Verification of the F-inequalities for \texorpdfstring{$q=25,17$}{q = 25, 17}}
\begin{proof}[Proof of Theorem~\ref{thm:weights}]
The degree is given by Lemma~\ref{lem:hbasic}. By Proposition~\ref{prop:criterion} we must prove
\eqref{eq:tiegoal} for every tie $A,B,C,D$ at centers $Z,W$ of distinct directions satisfying
\eqref{eq:tiecosts}. Replacing $(Z,W;A,B,C,D)$ by $(Z\cc,W\cc;D,C,B,A)$ gives a tie with
the same entries, and so does passing to $(W,Z;A,C,B,D)$. Hence we may assume that $Z$ is small.

As in the proof of Theorem~\ref{thm:uniform}, each of $R$ and $S$ contains
some $E\in\cE$ with $\ell_E=1$. Recall also that $\ell_T\ge-1$ always, and that $\ell_T<0$ only if
$T$ crosses both and misses $R$ or $S$ (Lemma~\ref{lem:loss}).

\smallskip
\noindent\emph{$W$ large.} By (C1) and Lemma~\ref{lem:loss}(3), $\ell_E\ge0$ for all $E\in\cE$.
Hence the members of $\cE$ contribute at least twice their weight to \eqref{eq:margin}, and even if
every member $T$ of the other families had $\ell_T=-1$, the total would be at least
\[
   2\cdot4000-3\cdot1300\quad(q=25),\qquad 2\cdot10^8-3\cdot612-10^4\cdot4896\quad(q=17),
\]
which is more than $2$.

\smallskip
\noindent\emph{Preliminaries for $W$ small.} By \eqref{eq:tiecosts} the entries of $AB$ at $Z$ and of
$AC$ at $W$ have minimal cost, so Lemma~\ref{lem:close} gives $\abs{Z\setminus AB}\le d/2$ and
$\abs{W\setminus AC}\le d/2$. As $D\cap P\subseteq Z\setminus AB$ and $D\cap Q\subseteq W\setminus AC$,
\begin{equation}\label{eq:Dsmall}
   \abs{D\cap P}\le d/2,\qquad\abs{D\cap Q}\le d/2 .
\end{equation}
Let $r_P$ be the number of exceptional sets whose trace on $P$ lies in $D$, define $r_Q$ in the
same way, and let $r_{PQ}$ be the number of exceptional sets contained in $D$. An exceptional set $E$ meets
$S$ by (C2), so by Lemma~\ref{lem:loss}(4) it has $\ell_E=-1$ if one of its traces on $P,Q$ lies in
$D$, and $\ell_E\ge0$ otherwise. It lies in $D$ if and only if both traces do. All other members
$E$ of $\cE$ have $\ell_E\ge0$. Therefore
\begin{equation}\label{eq:ecount}
   \sum_{E\in\cE}\ell_E\ \ge\ 2-r_P-r_Q+r_{PQ} .
\end{equation}
For the family $\cK$ we note two facts. First, $S\in\cK$ and $\ell_S=1$. Second,
\begin{equation}\label{eq:Ksafe}
   \text{if }r_P\ge1\text{ and }r_Q\ge1,\text{ then }\ell_K\ge0\text{ for all }K\in\cK .
\end{equation}
Indeed, if $\ell_K<0$, then $K$ crosses both and, by (C2), misses $S$ but not $R$. By
Lemma~\ref{lem:loss}(4) one of its traces on $P,Q$ lies in $A$. Choose exceptional sets $E,E'$ with
$E\cap P\subseteq D$ and $E'\cap Q\subseteq D$, possible since $r_P,r_Q\ge1$. By (C2), $K$ meets
both $E\cap P$ and $E'\cap Q$, so both traces of $K$ meet $D$, a contradiction.

\smallskip
\noindent\emph{$W$ small, $q=25$.} Here $d/2=6$, so by (C3) and \eqref{eq:Dsmall} $r_P\le1$ and
$r_Q\le1$. If $r_P+r_Q\le1$, then \eqref{eq:ecount} gives a contribution of at least $4000$ from
$\cE$, and the total is at least $4000-3\cdot1300>2$. If $r_P=r_Q=1$, the contribution of $\cE$ is
nonnegative, and that of $\cK$ is at least $3$ by \eqref{eq:Ksafe}.

\smallskip
\noindent\emph{$W$ small, $q=17$.} Here $d/2=4$. By (C4) and \eqref{eq:Dsmall}, $r_P\le2$ and
$r_Q\le2$, and every $T\in\cL$ has $\ell_T\ge0$. Indeed, if $T$ crosses both, it meets $S$, and if it
misses $R$ its traces on $P,Q$ have five labels and cannot lie in $D$. If $r_P+r_Q\le1$, the total
is at least $10^8-3\cdot612$. If $r_P=r_Q=1$, the total is at least $3$ by \eqref{eq:Ksafe}. By
symmetry it remains to consider the case $r_P=2$. In this case \eqref{eq:margin} can fail, and we
use a second entry for the flag $D$.

Put $J_0=D\cap P$ and $U=P\setminus J_0$. Since $D\cap P$ contains two different exceptional traces
and has at most four labels, $J_0$ is one of the sets of (C5). We have $\abs P=9$, $\abs U=5$ and
$\abs S=10$. Consider the center entry of $ABC=D\cc$ at $W$, which is an entry of the split
$\{D,D\cc\}$. Since $W=R\cup Q$, $R\subseteq A$ and $S\subseteq D$, we have
$ABC\symd W=U\cup(D\cap Q)$, and the cost of this entry is
\[
   9+5+\abs{D\cap Q}=\abs S+\abs{J_0}+\abs{D\cap Q}=\abs D=r(D).
\]
So it has minimal cost, and $g(D)\ge1+\sum_Tw_T\,p^T_W(ABC)$. Using it instead of the ordinary
entry at $D$, we see that \eqref{eq:tiegoal} follows from
\begin{equation}\label{eq:margin17}
   \sum_{T\in\cT}w_T\,\ell'_T\ \ge1,\qquad \ell'_T=\ell_T-\ind\{T\subseteq D\}+p_W^T(ABC).
\end{equation}
Let $T\in\cT$. The labels of $D$ outside $W$ form the set $S\cup J_0$, and $D\cap W=D\cap Q$ has
at most four labels, fewer than $T$. Hence
\begin{itemize}
\item if $T\subseteq D$ and $T$ crosses $W$, then $T\cap W\cap ABC=\emptyset$ and $p_W^T(ABC)=1$,
\item if $T\subseteq D$ and $T$ does not cross $W$, then $T\subseteq S\cup J_0$,
\item if $T$ crosses $W$ and $T\setminus W\subseteq U$, then $T\setminus W\subseteq ABC$, so
$p_W^T(ABC)=1$, and $T\not\subseteq D$.
\end{itemize}
It follows that $\ell'_T\ge\ell_T-1\ge-2$ for all $T$, and that for $\cA=\cE$ or $\cL$
\[
   \sum_{T\in\cA}\ell'_T\ \ge\ \sum_{T\in\cA}\ell_T-a_\cA+b_\cA+n_\cA ,
\]
where $n_\cA$ is the number of $T\in\cA$ that cross $W$ and satisfy $T\cap W\subseteq D$,
$T\not\subseteq D$ and $T\setminus W\not\subseteq U$. An exceptional set $E$ whose trace on $Q$
lies in $D$, but whose trace on $P$ does not, is of this kind since it crosses $W$,
$E\cap W=E\cap Q$ because $E$ misses $R$, and $E\setminus W$ meets $S$. There are $r_Q-r_{PQ}$ such
sets, so $n_\cE\ge r_Q-r_{PQ}$. With \eqref{eq:ecount}, $r_P=2$, and $\ell_T\ge0$ on $\cL$ we obtain
\[
   \sum_{E\in\cE}\ell'_E\ \ge\ b_\cE-a_\cE,\qquad\sum_{T\in\cL}\ell'_T\ \ge\ b_\cL-a_\cL .
\]
By (C5) either the first sum is at least $1$ and the second nonnegative, or the first is
nonnegative and the second is at least $1$. In both cases the left-hand side of
\eqref{eq:margin17} is at least $10^4-2\cdot3\cdot612>1$.
\end{proof}

\subsection{The cases \texorpdfstring{$q=13$ and $q=11$}{q = 13 and q = 11}}\label{sec:small}

For $q=13$ and $q=11$ we keep the costs of \S\ref{ss:entries} and give the
corrections by a table. By Proposition~\ref{prop:Dr}(2) it suffices to check
the F-inequalities for the four families (a)--(d) covering all critical partitions.

With $r$ as in \eqref{eq:r} we put $h(I)=M\,r(I)-g(I)$,
where $M$ is the integer in the table below and $g\colon2^V\to\bZ$ is a function with
$g(I)=g(I\cc)$ and $0\le g\le M/3$, which is constant on the orbits of a group $G$ of permutations
of $V$ preserving the set of blocks.
\begin{center}
\begin{tabular}{@{}crrrrrrr@{}}
\toprule
$q$&$n$&$M$&orbits&$\max g$&$h(\{i\})$&$h(\{i,j\})$&$h(H)$\\\midrule
$11$&$24$&$36$&$3\,412$&$12$&$36$&$72$&$215$\\
$13$&$28$&$18$&$31\,882$&$6$&$18$&$36$&$125$\\\bottomrule
\end{tabular}
\end{center}
Here $i\ne j$ are labels, $H$ is any block, and ``orbits'' is the number of orbits of the group
generated by $G$ and complementation on the subsets of $V$. The values in the last three columns
mean that $g$ vanishes on singletons and pairs and that $g(H)=1$.

\emph{The data.} Number the directions by $0,\dots,q-1,\infty$, and write $(i,e)$,
$e\in\{0,1\}$, for the label of the section $(-1)^e(T-iS)^d$, respectively $(-1)^eS^d$ for
$i=\infty$. The group $G$ is generated by the following four permutations of the labels, which
are induced by linear substitutions of $S,T$ and by multiplication of all forms by a nonsquare.
\begin{itemize}
\item $(i,e)\mapsto(i+1,e)$ for $i\ne\infty$, fixing the labels at $\infty$,
\item $(i,e)\mapsto(2i,e)$ for $i\ne\infty$, and $(\infty,e)\mapsto(\infty,1-e)$,
\item $(i,e)\mapsto(1/i,e')$, exchanging $0$ and $\infty$, where $e'=1-e$ if $i$ is a nonzero
nonsquare, or if $q=11$ and $i\in\{0,\infty\}$, and $e'=e$ otherwise,
\item $(i,e)\mapsto(i,1-e)$.
\end{itemize}
A subset of $V$ is encoded by the integer with binary digits $1$ at the positions $2i+e$ of its
labels $(i,e)$, where $\infty$ is given the index $q$. The orbits are ordered by their smallest
codes, and the values of $g$ on the orbits, in this order, are the successive hexadecimal digits
of the files \file{odd/q11.txt} and \file{odd/q13.txt}. The program \file{odd/tables.py}
checks that these digits agree with the tables in the two C++ programs used below.

\begin{theorem}\label{thm:tables}
For $q=11$ and $q=13$ the divisor $D_h$ is an integral F-nef divisor on $\oM_{0,2(q+1)}$, and
$\deg f_q^*D_h=-2(q+1)$.
\end{theorem}

\begin{proof}
The degree follows from \eqref{eq:paireddegree} and the table, giving
\[
  24\cdot215+12\cdot5\cdot72-11\cdot24\cdot36=-24,\qquad 28\cdot125+14\cdot6\cdot36-13\cdot28\cdot18=-28 .
\]
By Proposition~\ref{prop:Dr}(1), for every four-partition
\[
   r(AB)+r(AC)+r(BC)\ \ge\ r(A)+r(B)+r(C)+r(D) .
\]
If this inequality is strict, then \eqref{eq:fineq} holds, because the two
sides are integers and $0\le g\le M/3$. If it is an equality, the partition is critical,
and by Proposition~\ref{prop:Dr}(2) it belongs, after renaming the flags,
to one of the four families (a)--(d).
The programs \file{odd/q11.cpp} and \file{odd/q13.cpp} evaluate \eqref{eq:ftest} for all partitions of
these four families, up to the symmetries in $G$, and find no negative value.
In (a) they take one representative of each orbit under $G$ and complementation,
using the smaller side $X$ of the split or both sides if $\abs X=n/2$.
For $r(X)=\abs X\ge3$ they run through all unordered partitions of $X$ into three
nonempty parts.

In (b) and (c) the centers contain a fixed block at $\infty$. It suffices to
take the sets $A$ of least code in their orbits under the affine subgroup
generated by the first two permutations above, which fixes this block.
In (b) for each such $A$ with $r(A)=\kk+\abs{A\symd Z}$ the programs take all
nonempty subsets $B$ of $Z\setminus A$ and all unordered partitions of the
rest into two nonempty parts. In (c) they take the pairs $A\subsetneq X=ABC$
satisfying the two cost conditions and partition $X\setminus A$ into two
nonempty parts $B,C$, counting both orders.

In (d) the first center $Z$ contains the fixed block at $\infty$ and the
second center $W$ contains either block at $0$. This gives two choices
for $Z$ and four for $W$. The programs run through the $3^{2\kk}$ assignments of the labels
of $Z\symd W$ allowed by \eqref{eq:tie}, discarding those with $B$
or $C$ empty. For fixed $Z,W$ this leaves
$(3^{\abs P}-2^{\abs P})(3^{\abs Q}-2^{\abs Q})$ assignments, where
$P=Z\setminus W$ and $Q=W\setminus Z$. Thus, writing $F(t)=3^t-2^t$,
the eight choices of $Z,W$ give
\[
  4\bigl(F(\kk)^2+F(\kk-1)F(\kk+1)\bigr)
\]
evaluations in (d). The programs verify that every pair of centers
that can occur is equivalent under $G$ to one of the pairs considered.
The numbers of evaluations of \eqref{eq:ftest}, with repetitions, are as follows.
\begin{center}
\begin{tabular}{@{}lrr@{}}
\toprule
type&$q=11$&$q=13$\\\midrule
(a) no center&$108\,589\,691$&$10\,455\,165\,675$\\
(b) one center&$1\,795\,147$&$263\,522\,239$\\
(c) nested centers&$127\,636$&$20\,962\,210$\\
(d) different directions&$3\,506\,696$&$33\,729\,224$\\\bottomrule
\end{tabular}
\end{center}
The programs also check that the listed permutations preserve the set of blocks, expand the
orbits, and verify the entries of the first table.
\end{proof}
\begin{proof}[Proof of Theorem~\ref{thm:odd}]
The paired power curve is a closed immersion meeting the interior by
Proposition~\ref{prop:immersion}. An odd prime power $q\ge11$ is either larger than $25$ or one of
$11,13,17,19,23,25$. The divisor $D_q=D_h$ is provided by Theorem~\ref{thm:uniform} for $q>25$ and
for $q=19,23$, by Theorem~\ref{thm:weights} for $q=25,17$, and by Theorem~\ref{thm:tables} for
$q=13,11$.
\end{proof}

\appendix
\section{An elementary estimate of the cubic sum}\label{app:cubic}
We prove Lemma~\ref{lem:cubic} by a polynomial version of the degree argument of
Manin~\cite{manin1956cubic}. As in \S\ref{sec:signs}, $q$ is an odd prime power,
$\lambda\in\bF_q\setminus\{0,1\}$, and
$\Sigma_\lambda=\sum_{x\in\bF_q}\qc\bigl(x(x-1)(x-\lambda)\bigr)$.
Let $\phi(x)=x(x-1)(x-\lambda)$ and
\[
   B(x,u)=(x+u)(xu+\lambda)-2(1+\lambda)xu .
\]
A direct computation gives
\begin{align*}
   B(x,u)-(u-x)(xu-\lambda)&=2u(x-1)(x-\lambda),\\
   B(x,u)+(u-x)(xu-\lambda)&=2x(u-1)(u-\lambda),
\end{align*}
and multiplying these,
\begin{equation}\label{eq:Bidentity}
   B(x,u)^2-4\phi(x)\phi(u)=(u-x)^2(xu-\lambda)^2 .
\end{equation}
Consider the polynomial
\[
   \Phi(x,u,v)=(u-x)^2v^2-2B(x,u)\,v+(xu-\lambda)^2 .
\]
Expanding, one finds
\[
  \Phi=x^2u^2+x^2v^2+u^2v^2-2xuv(x+u+v)+4(1+\lambda)xuv-2\lambda(xu+xv+uv)+\lambda^2 ,
\]
so $\Phi$ is symmetric in its three variables. It has degree two in each variable, and we regard it as
a form of tridegree $(2,2,2)$ on $\bP^1\times\bP^1\times\bP^1$, so that each variable may take the
value $\infty$. By \eqref{eq:Bidentity}, as a quadratic polynomial in $v$ it has discriminant
$16\phi(x)\phi(u)$. (If $x$ and $u$ are the $x$-coordinates of two points $P,Q$ of the curve $y^2=\phi(x)$,
the roots of $\Phi$ in $v$ are the $x$-coordinates of $P\pm Q$. We will not use this.)

\smallskip
\emph{Step 1. The coefficients of $\Phi$ have no common zero.} We claim that for no point $(x,u)$ of
$\bP^1\times\bP^1$ over $\overline{\bF}_q$ do the three coefficients of $\Phi$, as a quadratic form in
$v$, vanish simultaneously. The leading coefficient $(u-x)^2$ vanishes only on the diagonal. At a
finite point $(x,x)$ the middle coefficient is $-2B(x,x)=-4\phi(x)$, and if $\phi(x)=0$, then
$x\in\{0,1,\lambda\}$ and the constant coefficient $(x^2-\lambda)^2$ is not zero, because
$\lambda\ne0,1$. At $(\infty,\infty)$ the constant coefficient, which is the square of a form of
bidegree $(1,1)$ with leading term $xu$, does not vanish.

\smallskip
\emph{Step 2. The degree rule.} Let $u$ be a rational function of $x$ of degree $m\ge0$. Constants,
including the constant $\infty$, have degree zero. Suppose that the two roots $v_1,v_2$ of
$\Phi(x,u(x),v)$, counted with multiplicity, are rational functions of $x$. Then
\begin{equation}\label{eq:degreerule}
   \deg v_1+\deg v_2=2m+2 .
\end{equation}
Indeed, write $u$ as a quotient of two coprime binary forms of degree $m$ in the homogeneous
coordinates of $x$. Substituting into $\Phi$ gives a quadratic form in $v$ whose three coefficients
are binary forms of degree $2m+2$, without common zero by Step~1. On the other hand, writing
$v_1,v_2$ as quotients $a_1/b_1$, $a_2/b_2$ of coprime binary forms of degrees
$n_1=\deg v_1$ and $n_2=\deg v_2$, the quadratic form $(b_1v-a_1)(b_2v-a_2)$ has coefficients
$b_1b_2$, $-(a_1b_2+a_2b_1)$, $a_1a_2$ of degree $n_1+n_2$, and these have no common zero since at a
common zero of $b_1b_2$ and $a_1a_2$ exactly one of the two terms of the middle coefficient
vanishes. The two triples of coefficients are proportional over the function field. Two
proportional triples of binary forms, neither of which has a common zero, differ by a constant
factor. Hence $n_1+n_2=2m+2$.

\smallskip
\emph{Step 3. The first two functions.} Take $u_0=x^q$, of degree $q$. Since $\phi$ has coefficients
in $\bF_q$, we have $\phi(x)\phi(x^q)=\phi(x)^{q+1}$, a square, and by \eqref{eq:Bidentity} the roots of
$\Phi(x,x^q,v)$ are the rational functions
\[
   u_{\pm1}=\frac{B(x,x^q)\mp2\phi(x)^{(q+1)/2}}{(x^q-x)^2}.
\]
Both numerators have degree $2q+1$, the degree of $B(x,x^q)$, since $3(q+1)/2<2q+1$. The
denominator has a double zero at every $a\in\bF_q$ and no other zeros, and we count the
cancellations for the upper sign. By \eqref{eq:Bidentity} the product of the two numerators is
$(x^q-x)^2(x^{q+1}-\lambda)^2$.

Let $a\in\bF_q$ with $\phi(a)\ne0$. Then $B(a,a)=2\phi(a)$ and $\phi(a)^{(q+1)/2}=\qc(\phi(a))\phi(a)$, so the
numerator of $u_1$ takes the value $2\phi(a)(1-\qc(\phi(a)))$ at $a$. If $\qc(\phi(a))=-1$, there is no
cancellation at $a$. If $\qc(\phi(a))=1$, the numerator of $u_1$ vanishes at $a$ while the numerator
of $u_{-1}$ does not. Since the product vanishes to order at least two at $a$, the numerator of
$u_1$ cancels both factors of the denominator.

Let $a\in\{0,1,\lambda\}$. Both numerators vanish at $a$, and their product vanishes to order
exactly two because $a^2\ne\lambda$. So each numerator vanishes simply, and one factor cancels.

Altogether the numerator and denominator of $u_1$ have a common factor of degree
$3+2\,\#\{a:\qc(\phi(a))=1\}=q+\Sigma_\lambda$, the last equality because $\phi(a)\ne0$
for exactly $q-3$ elements $a\in\bF_q$. Hence $\deg u_1=q+1-\Sigma_\lambda$,
and in the same way $\deg u_{-1}=q+1+\Sigma_\lambda$.

\smallskip
\emph{Step 4. Iteration.} Since $\Phi$ is symmetric, $\Phi(x,u_1,u_0)=0$. So one root of $\Phi(x,u_1,v)$ is
the rational function $u_0$, and therefore the other root, which we call $u_2$, is rational as
well. Continuing in both directions we obtain rational functions $u_j$, $j\in\bZ$, such that
$u_{j-1}$ and $u_{j+1}$ are the two roots of $\Phi(x,u_j,v)$. By the degree rule
\eqref{eq:degreerule} the degrees $d_j=\deg u_j$ satisfy $d_{j-1}+d_{j+1}=2d_j+2$, and with
$d_0=q$, $d_{\pm1}=q+1\mp \Sigma_\lambda$ this gives
\[
   d_j=q+j^2-j\Sigma_\lambda\qquad(j\in\bZ).
\]
Since $d_j\ge0$ and $d_{-j}\ge0$, we get $j\abs{\Sigma_\lambda}\le q+j^2$. \qed


\begin{thebibliography}{GKM02}

\bibitem[Ale26]{alexeev2026f-conjecture}
  Valery Alexeev, \emph{The F-conjecture is false},
  preprint, 2026, \href{https://arxiv.org/abs/2612.44920}{arXiv:2612.44920}.

\bibitem[AC98]{arbarello1998calculating-cohomology}
Enrico Arbarello and Maurizio Cornalba, \emph{Calculating cohomology groups of
  moduli spaces of curves via algebraic geometry}, Inst. Hautes \'{E}tudes Sci.
  Publ. Math. (1998), no.~88, 97--127.

\bibitem[GKM02]{gibney2002towards}
Angela Gibney, Sean Keel, and Ian Morrison, \emph{Towards the ample cone of
  {$\overline M_{g,n}$}}, J. Amer. Math. Soc. \textbf{15} (2002), no.~2,
  273--294.

\bibitem[KM13]{keel2013contractible}
Sean Keel and James McKernan, \emph{Contractible extremal rays on {$\overline
  M_{0,n}$}}, Handbook of moduli. {V}ol. {II}, Adv. Lect. Math. (ALM), vol.~25,
  Int. Press, Somerville, MA, 2013, \href{https://arxiv.org/abs/alg-geom/9607009}{arXiv:alg-geom/9607009}, pp.~115--130.

\bibitem[Man56]{manin1956cubic}
Yu.~I. Manin, \emph{On cubic congruences to a prime modulus}, Izv. Akad. Nauk
  SSSR Ser. Mat. \textbf{20} (1956), 673--678, English translation: Amer. Math.
  Soc. Transl. (2) \textbf{13} (1960), 1--7.

\bibitem[Sil09]{silverman2009arithmetic}
Joseph~H. Silverman, \emph{The arithmetic of elliptic curves}, second ed.,
  Graduate Texts in Mathematics, vol. 106, Springer, Dordrecht, 2009.

\end{thebibliography}
\end{document}